\documentclass[11pt,a4paper]{article}

\usepackage[utf8]{inputenc}
\usepackage[T1]{fontenc}
\usepackage{amsmath,amssymb,amsthm,mathtools}
\usepackage{geometry}
\usepackage{hyperref}
\usepackage{orcidlink}
\usepackage{booktabs}
\usepackage{enumitem}
\usepackage{xcolor}
\usepackage{graphicx}

\hypersetup{
    colorlinks=true,
    linkcolor=blue,
    citecolor=red,
    filecolor=magenta,
    urlcolor=black,
    pdftitle={Spectrum of the Neumann-Poincare operator and field concentration: a semiclassical approach for the case of close-to-touching spheres},
    pdfauthor={Konstantinos Alexopoulos, Bryn Davies, Pierre Millien},
    }

\theoremstyle{plain}
\newtheorem{theorem}{Theorem}
\newtheorem{proposition}[theorem]{Proposition}
\newtheorem{lemma}[theorem]{Lemma}
\newtheorem{corollary}[theorem]{Corollary}
\newtheorem{maintheorem}{Theorem}

\newtheorem{maincorollary}[maintheorem]{Corollary}
\theoremstyle{definition}
\newtheorem{definition}[theorem]{Definition}
\newtheorem{remark}[theorem]{Remark}

\newcommand{\Sop}{\mathcal{S}}
\newcommand{\Op}{\mathrm{Op}}
\newcommand{\R}{\mathbb{R}}
\newcommand{\C}{\mathbb{C}}
\newcommand{\dd}{\mathrm{d}}
\newcommand{\Ht}{\widetilde{H}}

\newcommand{\supp}{\operatorname{supp}}
\newcommand{\dist}{\operatorname{dist}}

\title{Spectrum of the Neumann--Poincar\'e operator and field concentration: a semiclassical approach for the case of close-to-touching spheres}
\author{Konstantinos Alexopoulos$^{1}$\,\orcidlink{0009-0002-2793-9483}
\and Bryn Davies$^{2}$\,\orcidlink{0000-0001-8108-2316}
\and Pierre Millien$^{3,*}$\,\orcidlink{0000-0001-8173-8098}}
\date{}

\begin{document}
\maketitle

{\footnotesize
$^1$ MAP5, Universit\'e Paris Cit\'e, CNRS, Paris, France.

$^2$ Mathematics Institute, University of Warwick, Coventry CV4 7AL, UK.

$^3$ ESPCI Paris, PSL University, CNRS, Institut Langevin, 1 rue Jussieu, F-75005 Paris, France.

$^*$ Corresponding author: \href{mailto:pierre.millien@espci.fr}{pierre.millien@espci.fr}
}

\begin{abstract}
When two plasmonic particles approach one another, their interaction can produce strongly localized electric fields in the narrowing gap. We investigate this phenomenon for two spheres in three dimensions, focusing on highly oscillatory modes concentrated near the contact region. Our approach combines layer-potential methods with a semiclassical analysis at the scale $h=\sqrt{\delta}$, where $\delta$ is the distance between the particles. After rescaling the facing surfaces, we use stationary phase to describe the action of the single-layer and Neumann--Poincar\'e operators on oscillating WKB states. An explicit eikonal equation then provides localized quasimodes in the natural energy space. This construction reveals both a densification of the Neumann--Poincar\'e spectrum throughout $[-1/2,1/2]$ and a concentration of the associated fields in the gap. For suitable energy-normalized spectral packets, we establish an electric-field $L^\infty$ lower bound of order $\delta^{-1}$. The resulting oscillatory states describe a dark-mode concentration mechanism, distinct from hotspots generated by far-field excitation of low-order modes.


\end{abstract}

\tableofcontents

\section{Introduction}
\label{sec:intro}
\subsection{Plasmonic resonances of coupled particles}\label{sec:plasmoniccontext}
Metallic nanoparticles support localized surface plasmons: collective oscillations of the conduction electrons that are resonantly excited by light and confine the electromagnetic
field to the surface on a scale much smaller than the wavelength
\cite{schuller2010plasmonics,giannini2011nanoantennas}. When two particles are close to each other,  coupling effects are observed. First, the resonances change: the plasmons of the two particles hybridize into modes of the pair \cite{nordlander2004hybridization,halas2011plasmons} and the dominant dipolar resonance shifts to the red as the gap closes, with a singular behavior in the limit of touching particles \cite{romero2006plasmons}. Second, the electric field concentrates in the gap, where its intensity exceeds that of the incident field by several orders of magnitude \cite{hao2004electromagnetic,xu2000electromagnetic}. These sites, called \emph{hotspots}, are the main electromagnetic contribution to the single-molecule sensitivity of surface-enhanced Raman scattering \cite{nie1997probing,kneipp1997single,xu2000electromagnetic,kleinman2013hotspots}. Coupled plasmonic structures with nanometric gaps have therefore become a central subject of study in nanophotonics; see the reviews \cite{halas2011plasmons,baumberg2019extreme} and references therein.

For subnanometric gaps, nonlocality and electron tunnelling become significant effects which limit the enhancement predicted by the classical local model \cite{ciraci2012probing,savage2012revealing,zhu2016quantum}; these effects are not included in the quasistatic model studied here.

\subsection{Link with the Neumann--Poincar\'e operator: problem formulation}

In the quasistatic approximation, plasmonic resonances were shown to be an eigenvalue
problem for the Neumann--Poincar\'e operator of the boundary of the
particles \cite{grieser2014plasmonic,ando2016analysis,ammari2016surfacemillien,kang2016spectral}.  The study of the resonance frequencies is therefore directly linked to the
study of the spectrum of the Neumann--Poincar\'e operator. Its eigenfunctions are the
surface charge distributions carried by the boundary of the particles at resonance, and the
electric field of a resonant mode is the gradient of the single-layer potential of its charge distribution. For the dimer, the two phenomena described above are therefore
spectral properties of the Neumann--Poincar\'e operator of two close-to-touching particles:
the resonances are described by the distribution of its eigenvalues as the gap closes, and
the field concentration by the behavior in the gap of the gradient of the single-layer
potentials of its eigenfunctions.

\subsection{Context}
\subsubsection{Spectral analysis of the Neumann--Poincar\'e operator}
The study of the spectrum of the Neumann--Poincar\'e operator has been a very active area of research in the last two decades.  For brevity we refer the reader to the excellent reviews \cite{ando2020spectral,kang2022spectral} for an overview of the main recent results on the topic.  We would like to highlight a series of papers by the group of Miyanishi, Ando, Kang and their co-authors \cite{MiyanishiRozenblum2019,miyanishi2018weyl,ando2019spectral2,ando2018exponential,ando2025carleman} where they used tools from classical pseudodifferential and microlocal analysis to compute the principal symbol of the Neumann--Poincar\'e operator and were able to derive several new results on the structure of the spectrum and properties of the eigenfunctions. In \cite{ando2022spectral} the authors got a densification result of the spectrum for domains that become nearly flat, computing coupling terms between the different edges with Poisson kernels.   The idea of computing the symbols for the Neumann--Poincar\'e  operator for a sphere dimer in our paper comes from their approach.   In \cite{ammari2024quantum},  using semiclassical analysis tools, the authors describe the spatial distribution of high-frequency plasmonic eigenmodes for a fixed geometry.

We would also like to mention the recent contribution \cite{lee2026spectral} which is the first attempt to include the non-locality effects mentioned above in the quasistatic model.

\subsubsection{Field concentration problems in close-to-touching obstacles}
Obtaining gradient estimates for the solutions of elliptic partial differential equations with piecewise coefficients that are constant on two inclusions a small distance $\delta$ apart is a question of interest in itself, independently of the plasmonic dimer problem.  Several notable results are available. Without being fully exhaustive,  we recall some that are closely related to our problem. For the conductivity equation with finite positive conductivities, the gradient of the potential is bounded independently of $\delta$ \cite{AmmariBonnetierTrikiVogelius2015}. For perfectly conducting inclusions it may blow up as $\delta\to0$, at the optimal rates $\delta^{-1/2}$ in two dimensions and $(\delta|\log\delta|)^{-1}$ in three dimensions \cite{AmmariKangLim2005,AmmariKangLeeLeeLim2007,BaoLiYin2009}; see the review
\cite{kang2022singular} and references therein.  The stress concentration between close-to-touching inclusions in
linear elasticity was characterized in
\cite{AmmariCiraoloKangLeeYun2013,KangYu2019,LimYu2017}. More recently, the question has been studied for wave problems in several asymptotic regimes: subwavelength acoustic resonators
\cite{AmmariDaviesYu2020,LiZhang2025,DongLiXu2025}, the Helmholtz and Maxwell systems in the quasistatic regime \cite{DengFangLiu2022,DengHuLiuTang2022,DengLiuZhu2025}, and high-index
dielectric particles \cite{AlexopoulosDaviesMillien2026}.

When the coefficients are allowed to change sign, as in the plasmonic case, the transmission
problem is no longer uniformly elliptic and falls outside the framework of the works above.
In two dimensions, where conformal maps are available, the asymptotics of the eigenvalues of
two close-to-touching inclusions as $\delta\to0$ were derived in \cite{BonnetierTriki2013,YuAmmari2019}, and the spectral resolution for two touching disks was obtained in \cite{JungLim2023}. In three dimensions, Pendry and co-authors used the method of transformation optics to study optical hotspot formation between metal spheres \cite{fernandez2010collection}, including calculating how the absorption spectrum and the spatial distribution of the plasmon modes vary with separation \cite{pendry2013capturing}. Subsequently, Yu and Ammari \cite{YuAmmari2018} obtained analytic solutions for two plasmonic spheres by connecting transformation optics with the method of image charges.  This approximation is exact in the limit of infinite permittivity
\cite[Section~5 and Appendix~D.1]{YuAmmari2018}. It yields approximate eigenvalues for the
axisymmetric modes, which tend to $\frac12$ as $\delta\to0$ for a fixed mode number
\cite[Section~7]{YuAmmari2018}.

The works closest to ours are those of Klimov and Guzatov \cite{KlimovGuzatov2007} and of
Schnitzer \cite{Schnitzer2015,Schnitzer2020} on two nearly touching spheres. Klimov and
Guzatov obtained analytical expressions for the resonant permittivities  and identified modes that are strongly localized between the spheres. Schnitzer derived, by matched asymptotic
expansions, approximations of the eigenvalues and eigenfunctions as $\delta\to0$ for modes
of fixed index. He pointed out that this analysis breaks down when the mode numbers are of order
$\delta^{-1/2}$, and that this regime requires WKB theory in addition to matched asymptotic
expansions \cite[Sections~IV.F and IX]{Schnitzer2020}. This is the regime studied in the present paper.

\subsection{Novelty and structure of the paper}
The novelty of the paper is the semiclassical description of the limit of near contact between the particles.  The small parameter $h=\sqrt{\delta}$ describes the closeness of the two particles and appears from an anisotropic rescaling of the contact zone.  This semiclassical approach is motivated by physical observations of the oscillating nature of the field in the gap zone.   These oscillations are fully described by a WKB-type analysis.  In the contact limit,  the operators (Neumann--Poincar\'e and single layer potential) have explicit symbols. The off-diagonal terms (coupling terms) dominate and the dependence on the geometry appears only through an effective radius quantity (see Proposition \ref{prop:limiting-amplitudes}). To quantify the action of the limiting operators on WKB-type modes we developed a general WKB action theorem (Proposition \ref{prop:wkb-action}) tailored for our problem.  The symbols appearing do not have the usual regularity and a microlocalization step is required (Section \ref{sec:microlocalisation})  before applying H\"ormander's theory.  Note that the approach does not rely on bi-spherical coordinates and could be used to deal with other geometries. From this theorem we are able to construct, for a fixed contrast parameter $\lambda$, an associated quasimode family whose phase oscillates on the scale of $\sqrt{\delta}$ in the gap region.  First we work with  the $L^2$ norm (Proposition \ref{prop:L2-quasimode}) and then extend to the Plemelj norm which is the relevant topology for the spectral study of the Neumann--Poincar\'e operator (Theorem \ref{thm:A}).  This requires the quantification of the action of the single layer potential on the WKB family,  which is possible through our general WKB action theorem.
The construction of the quasimode family for the Plemelj norm then gives two important results:
\begin{itemize}
\item the densification of the spectrum for the coupled Neumann--Poincar\'e operator (Corollary \ref{cor:B}),
\item the localization of the resonant part of the field in the gap, for which we provide a lower bound proportional to $\delta^{-1}$ in the $L^\infty$ norm.
\end{itemize}

\begin{figure}
    \centering
    \includegraphics[width=1\textwidth]
    {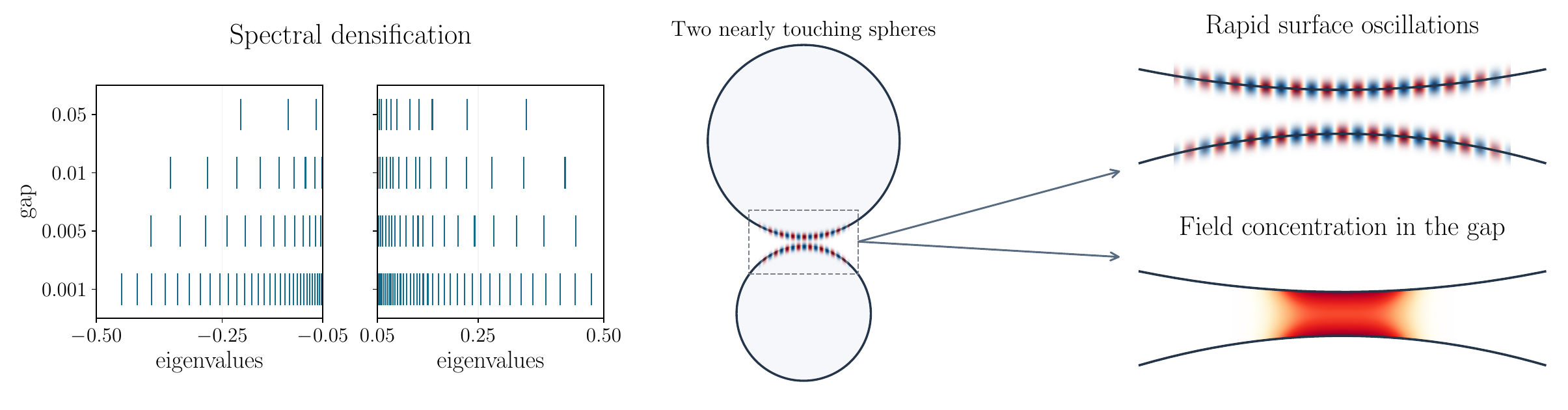}
    \caption{Spectral densification and field concentration for two nearly touching spheres. Left: computed eigenvalues of the coupled Neumann--Poincar\'e operator in the axisymmetric sector, restricted to densities with zero charge on each sphere, for four decreasing gaps. Right: schematic depiction of rapidly oscillating surface densities near the facing boundaries and the associated field concentration in the gap.}
    \label{fig:intro-overview}
\end{figure}

These two phenomena are illustrated in Figure~\ref{fig:intro-overview}: as the gap closes, the spectrum becomes increasingly dense, while the oscillatory charge distributions associated with our construction produce fields concentrated near the contact region.

\section{Formulation of the problem and main results}
The starting point is the quasistatic approximation of the scattering  by a dimer of metallic particles.
\subsection{The quasistatic transmission problem}
\label{sec:physical-setting}

Let $D_\delta=D_{1,\delta}\cup D_{2,\delta}\subset\R^3$ be the union
of two balls of radii $R_1,R_2>0$, and set
\begin{align}
\Gamma_\delta:=\partial D_\delta,\qquad
\dist(\Gamma_{1,\delta},\Gamma_{2,\delta})=\delta>0.
\end{align}

\subsubsection{Governing equation}

Let $\varepsilon_m>0$ and $\varepsilon_c(\omega)\in\C$, and define
\begin{align}
\varepsilon_\delta(x,\omega)=
\begin{cases}
\varepsilon_c(\omega),&x\in D_\delta,\\
\varepsilon_m,&x\in\R^3\setminus\overline{D_\delta}.
\end{cases}
\end{align}
For an incident electrostatic potential $u^{\rm in}$ harmonic in $\R^3$, seek
$u=u^{\rm in}+u^{\rm sc}$ satisfying
\begin{equation}\label{eq:physical-pde}
\left\{
\begin{aligned}
\nabla\cdot(\varepsilon_\delta\nabla u)&=0 &&\text{in }\R^3\setminus\Gamma_\delta,\\
u^{\rm sc}(x)&=O(|x|^{-1}) &&\text{as }|x|\to\infty.
\end{aligned}
\right.
\end{equation}
Across the boundary $\Gamma_\delta$ we impose the continuity of the potential $u^+=u^-$ and the continuity of flux $\varepsilon_m \partial_\nu u^+=\varepsilon_c(\omega) \partial_\nu u^-$.

\subsubsection{Boundary integral formulation}
We will characterise solutions using the layer potential operators defined in appendix~\ref{sec:NP}. These are boundary integral operators defined on the boundary of the particles $\Gamma_\delta$. The single-layer potential $\Sop_\Gamma$ allows us to write the scattered field in terms of a surface charge density function $\varphi\in H^{-1/2}(\Gamma)$ as
\begin{align}
u^{\rm sc}=\Sop_\delta[\varphi],
\end{align}
where we are using the notation $\Sop_\delta:=\Sop_{\Gamma_\delta}$. The single-layer potential is continuous across the boundary $\Gamma_\delta$ but its derivative has a jump, which is described by the Neumann--Poincar\'e operator $K_{\Gamma}^*$ through the jump relations \eqref{eq:jump}. This leads to the equation
\begin{align}
\bigl(\lambda(\omega)I-K_\delta^*\bigr)\varphi=\partial_\nu u^{\rm in}\big|_{\Gamma_\delta},\label{eq:physical-surface}
\end{align}
where we are similarly using the compact notation $K_\delta^*:=K_{\Gamma_\delta}^*$ and have introduced the contrast parameter
\begin{align}
\lambda(\omega):=\frac{\varepsilon_c(\omega)+\varepsilon_m}
{2(\varepsilon_c(\omega)-\varepsilon_m)}.\label{eq:contrast-parameter}
\end{align}
$K_\delta^*$ is compact and self-adjoint on the Plemelj space
$\mathcal H_\delta^*$ defined in Appendix~\ref{sec:NP}.

\subsection{Main results}
\begin{figure}
\centering
\includegraphics{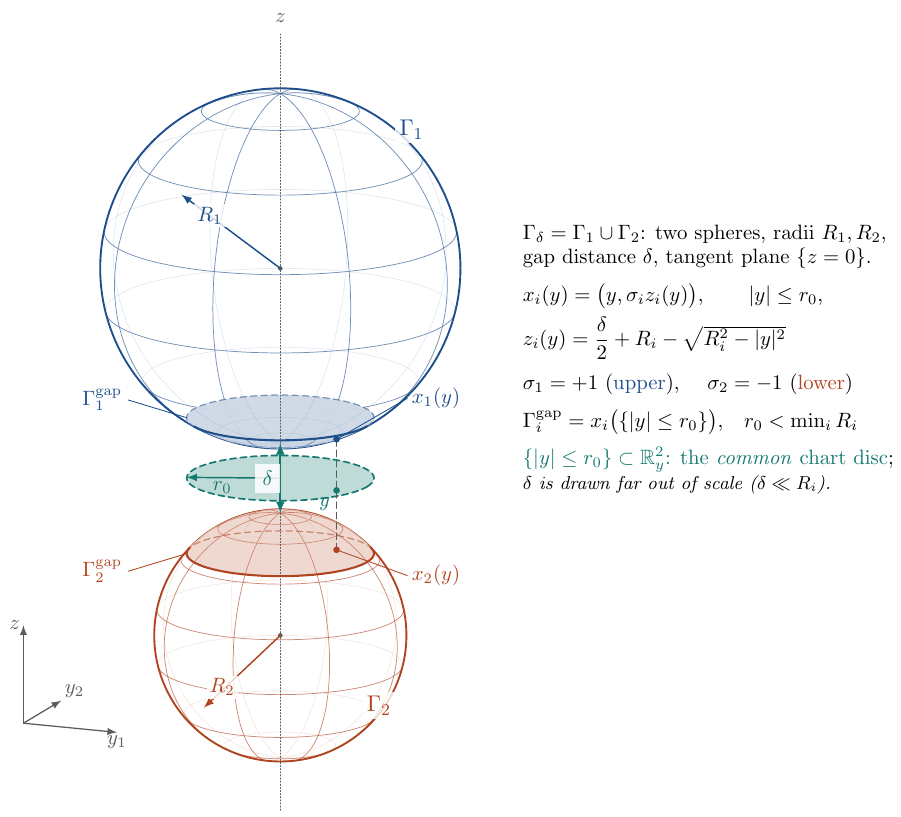}
\caption{Geometry of the dimer}
\label{fig:dimere}
\end{figure}

Denote
\begin{gather*}
h:=\sqrt\delta,\qquad
\lambda\in\bigl(0,\tfrac12\bigr),\qquad R_{\rm eff}=\frac{R_1R_2}{R_1+R_2},\\
\Ht(\tilde y)=\frac12+\frac{|\tilde y|^2}{4R_{\rm eff}},\qquad
v_\pm=\tfrac1{\sqrt2}(1,\pm1)^T .
\end{gather*}
We denote by $V_h$ the operator that transforms the densities when we rescale the facing caps (the parts of the particles nearest to the point of close approach, shaded in Figure~\ref{fig:dimere}); this will be introduced precisely in definition~\ref{def:Vh}.

\begin{maintheorem}[WKB quasimodes]\label{thm:A}
Let $\mathcal V\subset\R^2$ be open, $S\in C^\infty(\mathcal V;\R)$ with
\begin{align}\label{eq:eikonal-intro}
|\nabla S(\tilde y)|=\frac1{2\Ht(\tilde y)}\log\frac1{2\lambda},\qquad \tilde y\in\mathcal V,
\end{align}
$A\in C_c^\infty(\mathcal V)$, $A\not\equiv0$, and, for $h$ small,
\begin{align*}
\psi_h:=A\,e^{iS/h}v_-,\qquad
\varphi_h:=V_h^{-1}\psi_h,\qquad
q_h:=\varphi_h/\|\varphi_h\|_* .
\end{align*}
Then
\begin{gather*}
\|\varphi_h\|_*^2=h^2C_A+O(h^3)
\quad\text{and}\quad
\bigl\|(K^*_\delta-\lambda)q_h\bigr\|_*=O(\sqrt\delta),
\end{gather*}
with $$C_A=\int_{\R^2}\frac{1-2\lambda}{2|\nabla S|}|A|^2\,\dd\tilde y>0.$$
\end{maintheorem}

\begin{remark}[Dark modes]\label{rem:darkmodes}
Note that the quasimode family oscillates with a phase proportional to $\delta^{-\frac12}$ and its excitation by an incident field $\left\langle q_h, \partial_\nu u^{\rm in}\right\rangle_{\mathcal{H}^*}$ vanishes as $\delta \to 0$ if $u^{\rm in}$ is smooth near the contact point, with derivatives bounded
independently of $\delta$, as for a uniform field or a source at a fixed distance from the
particles.  These quasimodes are therefore \emph{dark modes}: their excitation requires incident fields that vary on
the scale $\delta$ near the contact point, such as a source located in the gap, see \cite{liu2009dark,gomez2013dark}.
\end{remark}

\begin{maincorollary}[Densification of the spectrum]\label{cor:B}
The following holds:
\begin{enumerate}[label=\textup{(\roman*)}]
\item $\lambda\in(-\tfrac12,\tfrac12)$ $\Rightarrow$
$\dist\bigl(\lambda,\sigma(K^*_\delta)\bigr)=O(\sqrt\delta)$.
\item $d_{\rm H}\bigl(\sigma(K^*_\delta),[-\tfrac12,\tfrac12]\bigr)\longrightarrow0$ as
$\delta\to0$, where $d_{\rm H} $ is the classical Hausdorff distance between compact sets.
\end{enumerate}
\end{maincorollary}

\begin{maintheorem}[Field enhancement in the gap]\label{thm:C}
Let $A$ and $q_h$ be as in Theorem~\ref{thm:A}, $\mathcal U\subset\R^2$ bounded and open with
$\supp A\Subset\mathcal U$, and $\sqrt\delta\ll\omega_h\ll1$. There is a finite combination
$\Phi_h$ of eigenfunctions of $K^*_\delta$ with eigenvalues in
$[\lambda-\omega_h,\lambda+\omega_h]$, with $\|\Phi_h\|_*=1$ and $\|\Phi_h-q_h\|_*=o(1)$,
whose potential $u_h:=\Sop_\delta[\Phi_h]$ satisfies
\begin{align*}
\int_{\R^3}|\nabla u_h|^2=1
\qquad\text{and}\qquad
\|\nabla u_h\|_{L^\infty(\Omega_{\rm gap}(h))}\ \ge\ \frac{c_{\lambda,\mathcal U}-o(1)}{\delta},
\end{align*}
where $\Omega_{\rm gap}(h)$ is the part of the gap above $h\,\mathcal U$
(Definition~\ref{def:gap}) and
\begin{align*}
c_{\lambda,\mathcal U}:=\biggl(\frac{\frac12+\lambda}{\int_{\mathcal U}2\Ht\,\dd\tilde y}\biggr)^{1/2}.
\end{align*}
More precisely, the energy of $u_h$ outside the particles concentrates in
$\Omega_{\rm gap}(h)$:
\begin{align*}
\int_{\Omega_{\rm gap}(h)}|\nabla u_h|^2\ \longrightarrow\ \tfrac12+\lambda .
\end{align*}
\end{maintheorem}

The function $\Phi_h$ is the normalised spectral projection of $q_h$ on
$[\lambda-\omega_h,\lambda+\omega_h]$ (Proposition~\ref{prop:spectral-packet}).

\begin{remark}[About Theorem~\ref{thm:C}] The rate $\delta^{-1}$ in Theorem~\ref{thm:C} is not comparable with the blow-up rates of the
conductivity problem, such as $(\delta|\log\delta|)^{-1}$ for two perfectly conducting
spheres \cite{BaoLiYin2009}. Those rates concern the solution generated by a fixed incident
field. Here $u_h$ is the potential of a combination of eigenfunctions, normalized by
$\int_{\R^3}|\nabla u_h|^2=1$, and the lower bound expresses that a fraction
$\frac12+\lambda$ of this energy is confined in $\Omega_{\rm gap}(h)$, whose volume is of
order $\delta^2$. The field generated by a given incident field also depends on its coupling
with $\Phi_h$ (see remark \ref{rem:darkmodes})  and on the losses in the physical parameters $\varepsilon_\delta$.
\end{remark}


\section{Geometry and rescaled operators}
\label{sec:rescaling}

We now start by introducing a few notations for the geometry and defining a change of variable to study the behavior of the operators when the gap distance $\delta$ goes to zero.

Denote $\sigma_1=1$, $\sigma_2=-1$, $r_0<\min(R_1,R_2)$. For $|y|\le r_0$:
\begin{align*}
x_i(y)=\bigl(y,\sigma_iz_i(y)\bigr),\qquad
z_i(y)=\frac{\delta}{2}+R_i-\sqrt{R_i^2-|y|^2},\qquad
\Gamma_i^{\rm gap}:=x_i(\{|y|\le r_0\}).
\end{align*}

\begin{figure}
\centering
\includegraphics[width=0.8\linewidth]{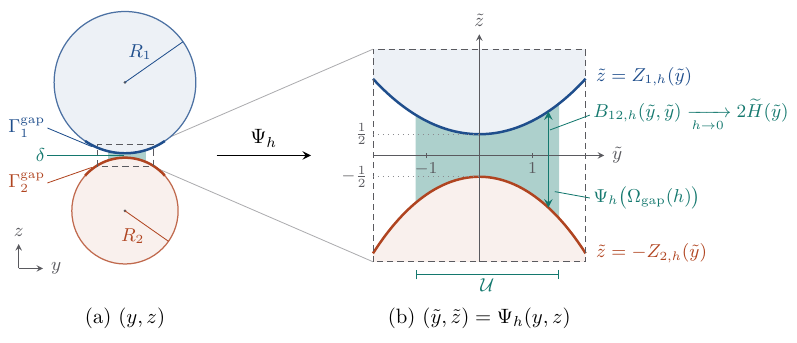}
\caption{The rescaling $\Psi_h(y,z)=(y/h,z/h^2)$, $h=\sqrt\delta$.}
\label{fig:rescaling}
\end{figure}

\subsection{Rescaled profiles}
\begin{definition}[Rescaling]\label{def:rescaling}
We define
$h:=\sqrt\delta$ and $\Psi_h:\R^3\to\R^3$, where $\Psi_h(y,z):=(\tilde y,\tilde z):=(y/h,\,z/h^2)$.
\end{definition}
We refer to Figure \ref{fig:rescaling} for a visual representation.
In the rescaled variables the caps are graphs:
\begin{gather*}
Z_{i,h}(\tilde y):=h^{-2}z_i(h\tilde y),
\qquad
\Psi_h\bigl(\Gamma_i^{\rm gap}\bigr)=\bigl\{\bigl(\tilde y,\sigma_iZ_{i,h}(\tilde y)\bigr):|\tilde y|\le r_0/h\bigr\}.
\end{gather*}
The limiting profiles are (all $O(\cdot)$ below are uniform in $|\tilde y|\le r_0/h$):
\begin{gather}
\Ht_i(\tilde y):=\frac12+\frac{|\tilde y|^2}{2R_i},
\qquad
\Ht:=\frac{\Ht_1+\Ht_2}2,
\label{eq:limiting-height}\\
Z_{i,h}=\Ht_i+\frac{h^2|\tilde y|^4}{8R_i^3}+O(h^4|\tilde y|^6),
\qquad
\nabla Z_{i,h}=\nabla\Ht_i+O(h^2|\tilde y|^3).
\label{eq:height-expansion}
\end{gather}
The vertical separation of the caps, where
$x_i(h\tilde y)-x_j(h\tilde y')=\Psi_h^{-1}\bigl(\tilde y-\tilde y',B_{ij,h}(\tilde y,\tilde y')\bigr)$, is given by:
\begin{gather}
B_{ij,h}(\tilde y,\tilde y'):=\sigma_iZ_{i,h}(\tilde y)-\sigma_jZ_{j,h}(\tilde y'),
\qquad
B_{ij,0}(\tilde y,\tilde y'):=\sigma_i\Ht_i(\tilde y)-\sigma_j\Ht_j(\tilde y'),
\label{eq:B}\\
i\neq j:\ |B_{ij,0}(\tilde y,\tilde y)|=2\Ht(\tilde y)\ge1,
\qquad
B_{ii,h}(\tilde y,\tilde y)=0 .
\label{eq:B-diag}
\end{gather}
The surface measure and outward normal at $x_i(h\tilde y)$ are given by:
\begin{gather}
\dd\sigma_i=h^2J_i\,\dd\tilde y,
\qquad
J_i(\tilde y;h):=\bigl(1+h^2|\nabla Z_{i,h}|^2\bigr)^{1/2}
=1+\frac{h^2|\tilde y|^2}{2R_i^2}+O(h^4|\tilde y|^4),
\label{eq:J}\\
\nu_i\bigl(x_i(h\tilde y)\bigr)=\frac{\bigl(h\nabla Z_{i,h}(\tilde y),-\sigma_i\bigr)}{J_i}.
\notag
\end{gather}
\begin{definition}[Gap regions]\label{def:gap}
Let $\mathcal U\subset\R^2$ be bounded, open and consider $0<\eta<\frac12$. We define:
\begin{align*}
\Omega_{\rm gap}(h):=\Psi_h^{-1}\bigl\{(\tilde y,\tilde z):\ \tilde y\in\mathcal U,\
-Z_{2,h}(\tilde y)<\tilde z<Z_{1,h}(\tilde y)\bigr\}
\end{align*}
and
\begin{align*}
\Omega^\eta_{\rm gap}(h):=\Psi_h^{-1}\bigl(\widetilde\Omega^\eta_{\rm gap}\bigr),\qquad
\widetilde\Omega^\eta_{\rm gap}:=\bigl\{(\tilde y,\tilde z):\ \tilde y\in\mathcal U,\
-\Ht_2(\tilde y)+\eta<\tilde z<\Ht_1(\tilde y)-\eta\bigr\}.
\end{align*}
\end{definition}
It follows that:
\begin{gather}
|\Omega_{\rm gap}(h)|=h^4\int_{\mathcal U}(Z_{1,h}+Z_{2,h})\,\dd\tilde y
=\delta^2\int_{\mathcal U}2\Ht\,\dd\tilde y\,\bigl(1+O(h^2)\bigr)
\label{eq:gap-volume}\\
\text{and}\qquad
\Omega^\eta_{\rm gap}(h)\subset\Omega_{\rm gap}(h),
\notag
\end{gather}
since $h$ is small.
\subsection{Rescaled operators}
We can now derive the effect of the rescaling on the different integral operators.
We start by introducing the rescaling of the densities:
\begin{definition}[Rescaled densities]\label{def:Vh}
We define
$$(V_{i,h}\phi)(\tilde y):=hJ_i(\tilde y;h)^{1/2}\phi\left(x_i(h\tilde y)\right),$$
where
$V_h=(V_{1,h},V_{2,h})$ is unitary and
$V_h: L^2(\Gamma_1^{\rm gap}\cup\Gamma_2^{\rm gap},\dd\sigma)\to L^2(B(0,r_0/h))^2$.
\end{definition}
We introduce a smooth cutoff function:
$0<r_1<r_0$, $\chi_{\rm cap}\in C_c^\infty(\{|y|<r_0\})$, $\chi_{\rm cap}=1$ on
$\{|y|\le r_1\}$, $\chi_h(\tilde y,\tilde y'):=\chi_{\rm cap}(h\tilde y)\chi_{\rm cap}(h\tilde y')$. We still denote by $\chi_{\rm cap}$ the function on $\Gamma_\delta$ equal to
$\chi_{\rm cap}(y)$ at $x_i(y)\in\Gamma_i^{\rm gap}$ and to $0$ on
$\Gamma_\delta\setminus(\Gamma_1^{\rm gap}\cup\Gamma_2^{\rm gap})$.  We are now ready to define the operators on the rescaled spherical caps:
\begin{definition}[Rescaled operators]
We define
\begin{align}\label{eq:Kh-Sh}
K_h^*:=V_h\chi_{\rm cap}K_\delta^*\chi_{\rm cap}V_h^{-1}
\qquad \text{ and }\qquad
\Sop_h:=V_h\chi_{\rm cap}\Sop_\delta\chi_{\rm cap}V_h^{-1},
\end{align}
where we extend by $0$ to $L^2(\R^2)^2$.
\end{definition}

\begin{lemma}[Exact kernels]\label{lem:kernels}
It holds that
\begin{align*}
K_{ij,h}^*(\tilde y,\tilde y')
&=-\frac{\sigma_ih}{4\pi}\,\chi_h(\tilde y,\tilde y')\Bigl(\frac{J_j(\tilde y')}{J_i(\tilde y)}\Bigr)^{1/2}
\frac{B_{ij,h}+\sigma_i\nabla Z_{i,h}(\tilde y)\cdot(\tilde y'-\tilde y)}
{\bigl(|\tilde y-\tilde y'|^2+h^2B_{ij,h}^2\bigr)^{3/2}},
\end{align*}
and
\begin{align*}
\Sop_{ij,h}(\tilde y,\tilde y')
&=-\frac{h}{4\pi}\chi_h(\tilde y,\tilde y')\bigl(J_i(\tilde y)J_j(\tilde y')\bigr)^{1/2}
\bigl(|\tilde y-\tilde y'|^2+h^2B_{ij,h}^2\bigr)^{-1/2}.
\end{align*}
\end{lemma}

\begin{proof}
For an operator $T$ on $\Gamma_1^{\rm gap}\cup\Gamma_2^{\rm gap}$ with kernel $T(x,x')$,
Definition~\ref{def:Vh} and $\dd\sigma_j=h^2J_j\,\dd\tilde y'$ \eqref{eq:J} give
\begin{gather}\label{eq:kernel-transport}
(V_hTV_h^{-1})_{ij}(\tilde y,\tilde y')
=h^2\bigl(J_i(\tilde y)J_j(\tilde y')\bigr)^{1/2}\,T\bigl(x_i(h\tilde y),x_j(h\tilde y')\bigr).
\end{gather}
For $x=x_i(h\tilde y)$, $x'=x_j(h\tilde y')$, the vertical separation of the caps and the
normal \eqref{eq:J} give
\begin{gather*}
x-x'=\Psi_h^{-1}\bigl(\tilde y-\tilde y',B_{ij,h}\bigr),\qquad
|x-x'|=h\bigl(|\tilde y-\tilde y'|^2+h^2B_{ij,h}^2\bigr)^{1/2},\\
\langle x-x',\nu_i(x)\rangle=-\frac{\sigma_ih^2}{J_i}\bigl(B_{ij,h}+\sigma_i\nabla Z_{i,h}\cdot(\tilde y'-\tilde y)\bigr).
\end{gather*}
Insert in $K^*_\delta(x,x')=\langle x-x',\nu_i(x)\rangle/(4\pi|x-x'|^3)$ and
$G(x,x')=-1/(4\pi|x-x'|)$ (Definition~\ref{def:layer}); the cutoffs give $\chi_h$.
\end{proof}

\section{Limiting amplitudes and action on WKB states}
\label{sec:symbol}
We are now ready to compute the symbols of the rescaled operators.
\subsection{Exact amplitudes of the rescaled operators}
We write the rescaled operators in amplitude form; for a symbol $a(\tilde y,\xi)$,
$\Op_h(a)$ is the standard (left) quantization \cite[chapter 4]{Zworski2012}:
\begin{align}
\Op_h^{\rm amp}(t)u(\tilde y)&:=\frac1{(2\pi h)^2}\int_{\R^2}\int_{\R^2}
e^{i(\tilde y-\tilde y')\cdot\xi/h}t(\tilde y,\tilde y',\xi)u(\tilde y')\,\dd\tilde y'\dd\xi,
\label{eq:amp-quantization}\\
\Op_h(a)&:=\Op_h^{\rm amp}(a(\tilde y,\xi)).\notag
\end{align}

The rescaled kernels of Lemma \ref{lem:kernels} vary in $\tilde y-\tilde y'$ at scale $h$. Their amplitude is the Fourier transform of the profile in the fast variable $v=(\tilde y-\tilde y')/h$:
\begin{lemma}[Amplitude of a kernel at scale $h$]\label{lem:kernel-amp}
Let $K(\tilde y,\tilde y')=h^{-2}Q\bigl(\tilde y,\tilde y';(\tilde y-\tilde y')/h\bigr)$ and,
for fixed $(\tilde y,\tilde y')$, let $t$ be the Fourier transform of $Q$ in $v$:
\begin{gather*}
t(\tilde y,\tilde y',\xi):=\int_{\R^2}Q(\tilde y,\tilde y';v)\,e^{-iv\cdot\xi}\,\dd v
\quad(\text{in }\mathcal S'(\R^2_v)),
\qquad t(\tilde y,\tilde y',\cdot)\in L^1(\R^2_\xi).
\end{gather*}
Then $K$ is the kernel of $\Op_h^{\rm amp}(t)$.
\end{lemma}
\begin{proof}
Fix $(\tilde y,\tilde y')$ and set $v=(\tilde y-\tilde y')/h$. By definition \eqref{eq:amp-quantization}, the kernel of $\Op_h^{\rm amp}(t)$ at $(\tilde y,\tilde y')$ is
\begin{align*}
\frac1{(2\pi h)^2}\int_{\R^2}e^{iv\cdot\xi}\,t(\tilde y,\tilde y',\xi)\,\dd\xi.
\end{align*}
Since $t(\tilde y,\tilde y',\cdot)\in L^1$ (and $Q$ is continuous in $v$), a simple Fourier inversion gives:
\begin{align*}
\frac1{(2\pi h)^2}\int_{\R^2}e^{iv\cdot\xi}\,t(\tilde y,\tilde y',\xi)\,\dd\xi = \frac1{h^2} Q(\tilde y , \tilde y';v) = K(\tilde y, \tilde y').
\end{align*}
\end{proof}
We can now compute the exact amplitude of the kernels given in Lemma~\ref{lem:kernels}.
We start with the off diagonal terms:
\begin{proposition}[Exact off-diagonal amplitudes]\label{prop:amp}
For $i\neq j$, we have
\begin{align}\label{eq:off-amplitude-representation}
K^*_{ij,h}=\Op_h^{\rm amp}(a_{ij,h}),\qquad
h^{-2}\Sop_{ij,h}=\Op_h^{\rm amp}(s_{ij,h}),
\end{align}
\begin{align}
 a_{ij,h}
 &=-\chi_h\left(\frac{J_j}{J_i}\right)^{1/2}
e^{-|B_{ij,h}||\xi|}\left[\frac{\sigma_i\operatorname{sgn}B_{ij,h}}2
 +\frac{ih}2\frac{\nabla Z_{i,h}(\tilde y)\cdot\xi}{|\xi|}\right],\label{eq:ah}\\
 s_{ij,h}
 &=-\chi_h\frac{(J_iJ_j)^{1/2}}{2|\xi|}e^{-|B_{ij,h}||\xi|}.\label{eq:sh}
\end{align}
\end{proposition}

\begin{proof}
We start with $K^*_{12,h}$.

\emph{Step 1: Expression as $h^{-2}Q(\tilde y, \tilde y';v)$:}
For $(i,j)=(1,2)$, $\sigma_1=1$ and
$B:=B_{12,h}(\tilde y,\tilde y')=Z_{1,h}(\tilde y)+Z_{2,h}(\tilde y')$.  Note that here $B\ge 1$.
With $v=(\tilde y-\tilde y')/h$,
\begin{align*}
|\tilde y-\tilde y'|^2+h^2B^2=h^2\bigl(|v|^2+B^2\bigr),\qquad
\nabla Z_{1,h}(\tilde y)\cdot(\tilde y'-\tilde y)=-h\,\nabla Z_{1,h}(\tilde y)\cdot v,
\end{align*}
so Lemma~\ref{lem:kernels} gives $K^*_{12,h}(\tilde y,\tilde y')=h^{-2}Q(\tilde y,\tilde y';v)$, where
\begin{align*}
Q(\tilde y,\tilde y';v):=-\frac{\chi_h}{4\pi}\Bigl(\frac{J_2(\tilde y')}{J_1(\tilde y)}\Bigr)^{1/2}
\frac{B-h\,\nabla Z_{1,h}(\tilde y)\cdot v}{(|v|^2+B^2)^{3/2}},
\end{align*}
now viewed as a function of three independent variables $(\tilde y,\tilde y',v)$.

\emph{Step 2: Fourier transform in $v$.} For $B\neq0$ (Poisson identities see Appendix~\ref{app:poisson}):
\begin{align*}
\int_{\R^2}\frac{B\,e^{-iv\cdot\xi}}{(|v|^2+B^2)^{3/2}}\,\dd v=2\pi\,\mathrm{sgn}(B)\,e^{-|B||\xi|},
\end{align*} and
\begin{align*}
\int_{\R^2}\frac{v\,e^{-iv\cdot\xi}}{(|v|^2+B^2)^{3/2}}\,\dd v=-2\pi i\,\frac{\xi}{|\xi|}\,e^{-|B||\xi|}\quad\text{in }\mathcal S'(\R^2).
\end{align*}
Since here $B\ge1$:
\begin{align*}
\int_{\R^2}Q(\tilde y,\tilde y';v)\,e^{-iv\cdot\xi}\,\dd v
=-\chi_h\Bigl(\frac{J_2}{J_1}\Bigr)^{1/2}e^{-B|\xi|}
\Bigl[\frac12+\frac{ih}{2}\,\frac{\nabla Z_{1,h}(\tilde y)\cdot\xi}{|\xi|}\Bigr]=a_{12,h}(\tilde y,\tilde y',\xi),
\end{align*}
which belongs to $L^1(\R^2_\xi)$.  Lemma~\ref{lem:kernel-amp} then gives
$K^*_{12,h}=\Op_h^{\rm amp}(a_{12,h})$.

\emph{Other blocks.} The other blocks are computed similarly.
 For $K^*_{21,h}$: $\sigma_2=-1$, $B_{21,h}\le-1$, same
identities. For $\Sop_{ij,h}=h^{-2}\cdot h^2Q^S$, with
$Q^S=-\frac{\chi_h}{4\pi}(J_iJ_j)^{1/2}\bigl(|v|^2+B_{ij,h}^2\bigr)^{-1/2}$, and we use the following Poisson identity:
\begin{align*}
\int_{\R^2}\frac{e^{-iv\cdot\xi}}{(|v|^2+B^2)^{1/2}}\,\dd v=\frac{2\pi}{|\xi|}\,e^{-|B||\xi|},\quad\text{in }\mathcal S'(\R^2)
\end{align*} to get the result.
\end{proof}

\begin{lemma}[Diagonal blocks]\label{lem:S-diag}
Let $\Omega\Subset\R^2_{\tilde y}\times(\R^2_\xi\setminus\{0\})$ and
$\vartheta,\vartheta_1\in C_c^\infty(\Omega)$ with $\vartheta_1=1$ near $\supp\vartheta$.
There exists $s^{\rm diag}_{i,h}\in C^\infty(\Omega)$,
uniformly bounded with all derivatives, such that
\begin{align}
&s^{\rm diag}_{i,h}(\tilde y,\xi)
=-\frac{1}{2|\xi|}
  +O_{C^\infty(\Omega)}(h^2),
\label{eq:diag-S-symbol}
\\
&\bigl(
h^{-2}\Sop_{ii,h}
-\Op_h(\vartheta_1 s^{\rm diag}_{i,h})
\bigr)\Op_h(\vartheta)
=O_{L^2\to L^2}(h^\infty),
\label{eq:diag-S-remainder}
\\
&\|K^*_{ii,h}\Op_h(\vartheta)\|_{L^2\to L^2}
\le C_\vartheta h^2.
\label{eq:diag-K-bound}
\end{align}
\end{lemma}
The operators $\Sop_{\Gamma_i}$ and $K^*_{\Gamma_i}$ are classical pseudo-differential operators of order $-1$ on the fixed sphere; the dilation $y=h\tilde y$, $\eta=\xi/h^2$ turns their
symbols into $h^{-2}p_i(h\tilde y,\xi/h^2)$ and $k_i(h\tilde y,\xi/h^2)$, which, away from
$\xi=0$, equal $-\frac1{2|\xi|}+O(h^2)$ and $O(h^2)$ by homogeneity of the principal symbol.
Near $\xi=0$ these rescaled symbols are not uniformly bounded, so the cutoffs are removed on
the fixed sphere. There they are supported in $\{|\eta|\ge ch^{-2}\}$, where each derivative
in $y$ costs at most $|\eta|^{1/2}$ and each derivative in $\eta$ gains $|\eta|^{-1}$; the
composition calculus of H\"ormander for such symbols \cite[\S18.1]{HormanderIII1985} shows
that this introduces an $O(h^\infty)$ remainder.   The details of the proof are given in Appendix~\ref{app:proof-S-diag}.

\subsection{Limiting amplitudes}
\begin{proposition}[Limiting amplitudes and principal symbols]\label{prop:limiting-amplitudes}
Let
\begin{align}
 a_0(\tilde y,\tilde y',\xi)
 &=-\frac12\begin{pmatrix}
 0&e^{-(\Ht_1(\tilde y)+\Ht_2(\tilde y'))|\xi|}\\
 e^{-(\Ht_2(\tilde y)+\Ht_1(\tilde y'))|\xi|}&0
 \end{pmatrix},\label{eq:a0}\\
 s_0^{\rm amp}(\tilde y,\tilde y',\xi)
 &=-\frac1{2|\xi|}\begin{pmatrix}
 1&e^{-(\Ht_1(\tilde y)+\Ht_2(\tilde y'))|\xi|}\\
 e^{-(\Ht_2(\tilde y)+\Ht_1(\tilde y'))|\xi|}&1
 \end{pmatrix}.\label{eq:s0-amp}
\end{align}
Define $a_h^{\rm off}$ by the exact off-diagonal amplitudes \eqref{eq:ah} with zero diagonal,
and $s_h^{\rm loc}$ by \eqref{eq:sh} off the diagonal and by $s^{\rm diag}_{i,h}$
(Lemma~\ref{lem:S-diag}) on the diagonal. Then, on every compact subset of
$\R^2_{\tilde y}\times\R^2_{\tilde y'}\times(\R^2_\xi\setminus\{0\})$,
\begin{align}\label{eq:amplitude-convergence}
 a_h^{\rm off}=a_0+O_{C^\infty}(h)\quad \text{ and } \quad
 s_h^{\rm loc}=s_0^{\rm amp}+O_{C^\infty}(h^2).
\end{align}
The diagonal restrictions are, for $v_\pm=\tfrac1{\sqrt2}(1,\pm1)^T$:
\begin{align}
 k_0(\tilde y,\xi)&:=a_0(\tilde y,\tilde y,\xi)
 =-\frac12e^{-2\Ht(\tilde y)|\xi|}\tau_1,\label{eq:k0}\\
 s_0(\tilde y,\xi)&:=s_0^{\rm amp}(\tilde y,\tilde y,\xi)
 =-\frac1{2|\xi|}\left(I+e^{-2\Ht(\tilde y)|\xi|}\tau_1\right),\label{eq:s0}
\end{align}
where $\tau_1=\begin{psmallmatrix}0&1\\1&0\end{psmallmatrix}$.  We also have:
\begin{align}\label{eq:symbol-branches}
 k_0v_\pm=\mp\frac12e^{-2\Ht|\xi|}v_\pm \quad \text{ and } \quad
 s_0v_\pm=-\frac{1\pm e^{-2\Ht|\xi|}}{2|\xi|}v_\pm.
\end{align}
\end{proposition}
\begin{remark} Looking at \eqref{eq:a0},  we can see that in the contact limit only the off-diagonal terms are present.  This gives a very natural interpretation of the lack of convergence of the usual surface spherical harmonic expansions for the charge distribution (or vector SHE for the field) for the sphere dimer.   Indeed, the spherical harmonics are the eigenvectors of the diagonal terms (vector spherical harmonics  being the eigenvectors of the diagonal volume integral operator), which do not appear in the limiting expression.  There is therefore no reason for the eigenvectors of the diagonal operators to be a good basis for the representation of coupled plasmons in this regime.  It can be interpreted as if we are leaving the so-called \emph{hybridization} regime (see for example \cite{pascale2019full}) when $\delta$ is sufficiently small.
\end{remark}

\begin{proof}[Proof of Proposition~\ref{prop:limiting-amplitudes}]

Fix a compact $\mathcal K\Subset\R^2_{\tilde y}\times\R^2_{\tilde y'}\times(\R^2_\xi\setminus\{0\})$. Note that all estimates below are in $C^\infty(\mathcal K)$.

\emph{Off-diagonal entries.}
We recall \begin{align}
a_{ij,h}  =-\chi_h\left(\frac{J_j}{J_i}\right)^{1/2}
e^{-|B_{ij,h}||\xi|}\left[\frac{\sigma_i\operatorname{sgn}B_{ij,h}}2
 +\frac{ih}2\frac{\nabla Z_{i,h}(\tilde y)\cdot\xi}{|\xi|}\right]\tag{\ref{eq:ah}}
 \end{align}
 and
\begin{align}
s_{ij,h}=-\chi_h\frac{(J_iJ_j)^{1/2}}{2|\xi|}e^{-|B_{ij,h}||\xi|}. \tag{\ref{eq:sh}}
\end{align}
For $h$ small, $\chi_h=1$ on $\mathcal K$, and
by \eqref{eq:height-expansion}, \eqref{eq:J},
$$Z_{i,h}=\Ht_i+O(h^2),\qquad J_i=1+O(h^2).$$
 For $i\neq j$, $\sigma_j=-\sigma_i$, so
$$B_{ij,h}=\sigma_i\bigl(Z_{i,h}(\tilde y)+Z_{j,h}(\tilde y')\bigr);$$ hence
$\sigma_i\operatorname{sgn}(B_{ij,h})=1$ and
$$e^{-|B_{ij,h}||\xi|}=e^{-(\Ht_i(\tilde y)+\Ht_j(\tilde y'))|\xi|}+O(h^2).$$
The term $\frac{ih}2\nabla Z_{i,h}\cdot\xi/|\xi|$ is $O(h)$, so $a_{ij,h}=(a_0)_{ij}+O(h)$;
\eqref{eq:sh} contains no such term, so $s_{ij,h}=(s_0^{\rm amp})_{ij}+O(h^2)$.

\emph{Diagonal entries.} By definition, $a_h^{\rm off}$ and $a_0$ have zero diagonal entries, so
there is nothing to prove for $a$. The diagonal entries of $s_h^{\rm loc}$ are
$s^{\rm diag}_{i,h}(\tilde y,\xi)$, which do not depend on $\tilde y'$.
The set of $(\tilde y,\xi)$ such that $(\tilde y,\tilde y',\xi)\in\mathcal K$ for some $\tilde y'$ is a
compact subset of $\R^2_{\tilde y}\times(\R^2_\xi\setminus\{0\})$.  Using
Lemma~\ref{lem:S-diag} with $\Omega$ a small open neighborhood of this set, \eqref{eq:diag-S-symbol} gives, on
$\mathcal K$,
$$
s^{\rm diag}_{i,h}(\tilde y,\xi)=-\frac1{2|\xi|}+O(h^2)=(s_0^{\rm amp})_{ii}+O(h^2).$$
Finally, $\Ht_1+\Ht_2=2\Ht$ and $\tau_1v_\pm=\pm v_\pm$ give
\eqref{eq:k0}--\eqref{eq:symbol-branches}.
\end{proof}

\subsection{Microlocalization near a WKB state}\label{sec:microlocalisation}
The amplitudes of the rescaled operators are not smooth at $\xi=0$, so the symbolic calculus
and the stationary phase cannot be applied to them directly. A WKB state
$A_he^{iS/h}$ is concentrated in phase space near $\{\xi=\nabla S(\tilde y)\}$, where
$|\xi|$ is bounded below (Lemma~\ref{lem:wkb-wavefront}). On WKB states, this allows us to
replace each block of the rescaled operators, up to $O(h^\infty)$, by an operator whose
amplitude is supported away from $\xi=0$: the off-diagonal amplitudes are cut off near this
set (Lemma~\ref{lem:micro-off}), and the diagonal single-layer block acts as the
quantization of its localized symbol (Lemma~\ref{lem:diag-S-action}). The diagonal
Neumann--Poincar\'e block is of order $h^2$ on WKB states (Lemma~\ref{lem:diag-K-action}).
These localized operators are the input of the WKB action theorem of
Section~\ref{sec:wkb-action}.

\begin{figure}
\centering
\includegraphics[width=0.8\linewidth]{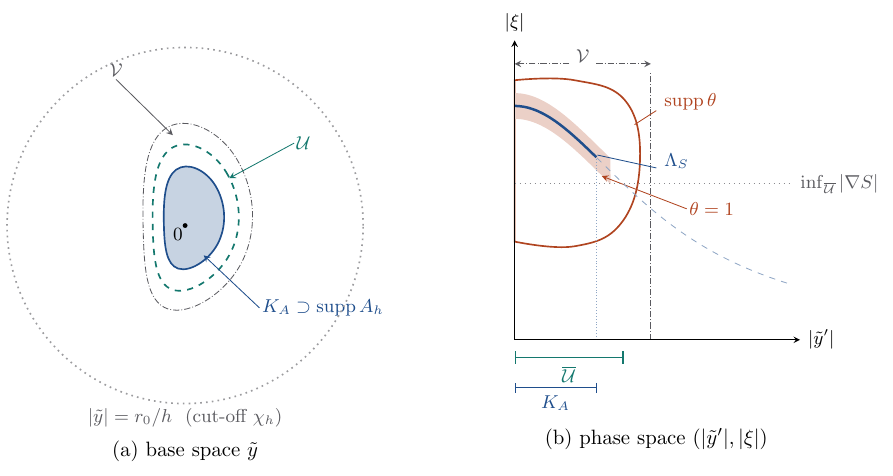}
\caption{The sets of Section \ref{sec:microlocalisation}.}
\label{fig:sets}
\end{figure}

Let $\mathcal U\Subset\mathcal V\subset\R^2$, $S\in C^\infty(\mathcal V;\R)$,
$\inf_{\overline{\mathcal U}}|\nabla S|>0$,
$(A_h)$ bounded in $C_c^\infty(\mathcal U;\C^2)$, and
$\bigcup_h\operatorname{supp}A_h\subset K_A\Subset\mathcal U$. We refer to Figure \ref{fig:sets} for an illustration.

Set
\begin{gather}
\psi_h=A_he^{iS/h},\qquad
\Lambda_S=\{(\tilde y,\nabla S(\tilde y)):\tilde y\in K_A\},\notag\\
\theta\in C_c^\infty(\mathcal V\times(\R^2\setminus\{0\})),\quad
\theta=1\text{ near }\Lambda_S.\label{eq:theta}
\end{gather}

\begin{lemma}[Semiclassical localization of a WKB state \cite{Zworski2012}]
\label{lem:wkb-wavefront}
Let $A_h\in C_c^\infty(\R^2)$ be uniformly
bounded in $C^\infty$, with
$\supp A_h\subset K\Subset\R^2$.
Let $S$ be smooth and real near $K$, and set
$\psi_h=A_he^{iS/h}$.

If $\theta\in C_c^\infty(\R^4)$ satisfies
$\theta=1$ near
$$ \Lambda_{S,K}=\{(\tilde y,\nabla S(\tilde y)):\tilde y\in K\},$$
then
\begin{align}
\Op_h(\theta)\psi_h
=\psi_h+O_{L^2}(h^\infty).
\label{eq:wkb-wavefront}
\end{align}
\end{lemma}

\begin{proof}
This is a direct extension of the WKB wavefront localization in
\cite[Section~8.4, Example~(ii)]{Zworski2012} to amplitudes depending on $h$, uniformly bounded
in $C^\infty$. Choose $\rho\in C_c^\infty(\R^2_\xi)$, equal to $1$ near $\nabla S(K)$. Then
\begin{align*}
\psi_h-\Op_h(\theta)\psi_h
&=(I-\Op_h(\rho))\psi_h+\Op_h(\rho-\theta)\psi_h.
\end{align*}
The first term is $O_{L^2}(h^\infty)$ by non-stationary phase in $\tilde y'$, since
$|\nabla S(\tilde y')-\xi|\ge c(1+|\xi|)$ on $\supp(1-\rho)\times K$.

For the second term, the phase is $$
\Phi=(\tilde y-\tilde y')\cdot\xi+S(\tilde y'),
\qquad \nabla_{(\tilde y',\xi)}\Phi=(\nabla S(\tilde y')-\xi,\tilde y-\tilde y').$$
Its stationary points lie in $\Lambda_{S,K}$, where $\rho-\theta=0$ in a neighbourhood; hence
$|\nabla_{(\tilde y',\xi)}\Phi|\ge c(1+|\tilde y|)$ on the support of the integrand, and
non-stationary phase gives $O_{L^2}(h^\infty)$.
\end{proof}

We now show that, on a WKB state, the exact off-diagonal amplitudes can be replaced by their
localizations near $\Lambda_S$, up to $O(h^\infty)$.
First we deal with the off-diagonal symbols (Lemma~\ref{lem:micro-off}) and then the diagonal symbols for the single layer (Lemma~\ref{lem:diag-S-action}) and the Neumann--Poincar\'e operator (Lemma~\ref{lem:diag-K-action}).
\begin{lemma}[Microlocalization of the exact off-diagonal amplitudes]
\label{lem:micro-off}
Let $t_h^{\rm off}\in\{a_h^{\rm off},s_h^{\rm off}\}$, where the entries
are the exact amplitudes \eqref{eq:ah}--\eqref{eq:sh}, and set
$\widetilde t_h^{\rm off}(\tilde y,\tilde y',\xi)
=t_h^{\rm off}(\tilde y,\tilde y',\xi)\theta(\tilde y',\xi)$.
Then
\begin{align}\label{eq:off-microlocalization}
\Op_h^{\rm amp}(t_h^{\rm off})\psi_h
=\Op_h^{\rm amp}(\widetilde t_h^{\rm off})\psi_h+O(h^\infty)
\quad\text{uniformly for }\tilde y\in\mathcal U
\text{ (hence in $L^2(\mathcal U)$).}
\end{align}
\end{lemma}
\begin{proof}
We use the explicit expressions \eqref{eq:ah}--\eqref{eq:sh} of the amplitudes
$a_h^{\rm off}$ and $s_h^{\rm off}$ to obtain integrable bounds in $\xi$ for all their
derivatives in $\tilde y'$, which allow repeated integration by parts away from $\Lambda_S$.
Since $\theta=1$ near $\Lambda_S$,
there exists $c>0$ such that$$ |\nabla S(\tilde y')-\xi|\ge c
\quad\text{on }\supp((1-\theta)A_h).$$
Moreover, $|B_{ij,h}|\ge1$ for $i\ne j$, so
\eqref{eq:ah}--\eqref{eq:sh} imply, for every
multi-index $\beta$,
$$\sup_{h,\tilde y\in\mathcal U}
\int_{\R^2}
\sup_{\tilde y'\in K_A}
|\partial_{\tilde y'}^\beta
t_h^{\rm off}(\tilde y,\tilde y',\xi)|
\,\dd\xi<\infty.$$
Set
$$\Phi=(\tilde y-\tilde y')\cdot\xi+S(\tilde y'),
\qquad
\mathcal D_h=
\frac{h}{i}
\frac{\nabla S(\tilde y')-\xi}
{|\nabla S(\tilde y')-\xi|^2}
\cdot\nabla_{\tilde y'}.$$
Since $\mathcal D_he^{i\Phi/h}=e^{i\Phi/h}$,
repeated integration by parts in $\tilde y'$
gives, for every $N\ge0$,
$$\sup_{\tilde y\in\mathcal U}
\left|
\Op_h^{\rm amp}
\bigl((1-\theta)t_h^{\rm off}\bigr)\psi_h
\right|
\le C_Nh^{N-2}.$$
This proves \eqref{eq:off-microlocalization}.
\end{proof}

\begin{lemma}[Localized diagonal single-layer action]\label{lem:diag-S-action}
Choose $\vartheta_1\in C_c^\infty(\mathcal V\times(\R^2\setminus\{0\}))$,
$\vartheta_1=1$ near $\operatorname{supp}\theta$.
Then, in $L^2(\mathcal U)$, it holds
\begin{align}\label{eq:diag-S-local-action}
h^{-2}\Sop_{ii,h}\psi_h
=\Op_h(\vartheta_1s^{\rm diag}_{i,h})\psi_h+O(h^\infty).
\end{align}
\end{lemma}

\begin{lemma}[Localized diagonal NP action]\label{lem:diag-K-action}
It holds that
\begin{align}\label{eq:diag-K-action}
\|K^*_{ii,h}\psi_h\|_{L^2(\mathcal U)}=O(h^2).
\end{align}
\end{lemma}
The proofs of Lemma~\ref{lem:diag-S-action} and \ref{lem:diag-K-action} are given in the appendices \ref{app:proofsdiagaction} and \ref{app:proofkdiagaction}, respectively.
\begin{remark}\label{rem:sphere-identity}
On a sphere of radius $R_i$, $\langle x-x',\nu_x\rangle=|x-x'|^2/(2R_i)$ for $x,x'\in\Gamma_i$,
hence $K^*_{\Gamma_i}=-\frac1{2R_i}\Sop_{\Gamma_i}$
(\cite[Lemma~2.3]{kang1999inverse}; see also \cite[(3.10)]{ammari2012spectral}) and
$K^*_{ii,h}=-\frac1{2R_i}\Sop_{ii,h}$. Lemma~\ref{lem:diag-K-action} then follows from
Lemma~\ref{lem:diag-S-action}, since $\Op_h(\vartheta_1s^{\rm diag}_{i,h})$ is bounded on
$L^2$ uniformly in $h$. We do not use this identity: the proof of the result above only uses that
$K^*_{\Gamma_i}$ is a pseudo-differential operator of order $-1$, which is not specific to
spheres; see \cite{miyanishi2018weyl}.
\end{remark}
\subsection{A general WKB action theorem}\label{sec:wkb-action}

\begin{proposition}[Action of localized amplitudes on WKB states]
\label{prop:wkb-action}
Let $t_h(\tilde y,\tilde y',\xi)$ be smooth matrix-valued amplitudes
with uniform $C^\infty$ bounds for $\tilde y\in\overline{\mathcal U}$.
Assume $t_hA_h$ is supported in a fixed compact set in
$(\tilde y',\xi)$ and $t_h=t_0+O_{C^\infty}(h)$ near $\{(\tilde y,\tilde y,\nabla S(\tilde y)):\tilde y\in K_A\}$.  Then,
uniformly for $\tilde y\in\mathcal U$ (hence in $L^2(\mathcal U)$),
\begin{align}\label{eq:wkb-action}
\Op_h^{\rm amp}(t_h)\psi_h
=e^{iS/h}\bigl[t_0(\tilde y,\tilde y,\nabla S(\tilde y))A_h(\tilde y)
 +hB_h(\tilde y)\bigr]+O(h^2).
\end{align}
where $(B_h)$ is bounded in $C_c^\infty(\mathcal U;\C^2)$ with supports
in $K_A$.
\end{proposition}
\begin{proof}
We write $\Op_h^{\rm amp}(t_h)\psi_h(\tilde y)$ as an oscillatory integral in
$w=(\tilde y',\xi)\in\R^4$ with parameter $\tilde y\in\overline{\mathcal U}$, and apply the
stationary phase theorem \cite[Thm.~7.7.5]{hormander2015analysis1} with a constant
independent of $\tilde y$ and $h$. The details are given in Appendix~\ref{app:proofwkb}.
\end{proof}

\begin{corollary}[Action of the rescaled boundary operators]
\label{cor:rescaled-wkb-action}
For every $\psi_h=A_he^{iS/h}$ as above, in $L^2(\mathcal U)$,
\begin{align}
 K_h^*\psi_h
 &=e^{iS/h}\bigl[k_0(\tilde y,\nabla S)A_h+hB_h^K\bigr]+O(h^2),
 \label{eq:Kh-wkb-action}\\
 h^{-2}\Sop_h\psi_h
 &=e^{iS/h}\bigl[s_0(\tilde y,\nabla S)A_h+hB_h^S\bigr]+O(h^2),
 \label{eq:Sh-wkb-action}
\end{align}
where $(B_h^K)$ and $(B_h^S)$ are bounded in $C_c^\infty(\mathcal U;\C^2)$,
with supports in $K_A$.
\end{corollary}
\begin{proof}
We treat separately the off-diagonal and the diagonal blocks of $K_h^*$ and $h^{-2}\Sop_h$.
The diagonal blocks are scalar, hence we use $\psi_h$ and $A_h$ to denote the $i$-th
components.

We start with the \emph{off-diagonal blocks}.  By Proposition~\ref{prop:amp}, the off-diagonal parts of $K_h^*$ and $h^{-2}\Sop_h$ are $\Op_h^{\rm amp}(a_h^{\rm off})$ and
$\Op_h^{\rm amp}(s_h^{\rm off})$. Let $t_h^{\rm off}$ be one of these two amplitudes and $t_0$
its limit in \eqref{eq:amplitude-convergence}: $t_0=a_0$,  or respectively
$t_0=s_0^{\rm amp}+\frac1{2|\xi|}I$, the off-diagonal part of $s_0^{\rm amp}$. By
Lemma~\ref{lem:micro-off}, uniformly on $\mathcal U$,
\begin{align*}
\Op_h^{\rm amp}(t_h^{\rm off})\psi_h
=\Op_h^{\rm amp}(\theta\,t_h^{\rm off})\psi_h+O(h^\infty),\qquad\theta=\theta(\tilde y',\xi).
\end{align*}
We check the assumptions of Proposition~\ref{prop:wkb-action} for $\theta\,t_h^{\rm off}$, with
limit $\theta\,t_0$. The set $\overline{\mathcal U}\times\supp\theta$ is a compact subset of
$\R^2_{\tilde y}\times\R^2_{\tilde y'}\times(\R^2_\xi\setminus\{0\})$. On this set,
$t_h^{\rm off}$ is smooth for $h$ small, and \eqref{eq:amplitude-convergence} gives
$\theta\,t_h^{\rm off}=\theta\,t_0+O_{C^\infty}(h)$. Moreover, $\theta\,t_h^{\rm off}A_h$ is
supported in $\supp\theta$, and $\theta\,t_0=t_0$ near the points
$(\tilde y,\tilde y,\nabla S(\tilde y))$, $\tilde y\in K_A$, since $\theta=1$ near $\Lambda_S$.
Proposition~\ref{prop:wkb-action} then gives, uniformly on $\mathcal U$,
\begin{align*}
\Op_h^{\rm amp}(t_h^{\rm off})\psi_h
=e^{iS/h}\bigl[t_0(\tilde y,\tilde y,\nabla S)A_h+hB_h\bigr]+O(h^2).
\end{align*}
Then we deal with the \emph{diagonal blocks of the single layer.} By \eqref{eq:diag-S-local-action}, in
$L^2(\mathcal U)$,
\begin{align*}
h^{-2}\Sop_{ii,h}\psi_h=\Op_h(\vartheta_1s^{\rm diag}_{i,h})\psi_h+O(h^\infty).
\end{align*}
We apply Proposition~\ref{prop:wkb-action} to the amplitude
$\vartheta_1(\tilde y,\xi)s^{\rm diag}_{i,h}(\tilde y,\xi)$, which does not depend on
$\tilde y'$. It is supported in $\supp\vartheta_1$, a compact subset of
$\R^2_{\tilde y}\times(\R^2_\xi\setminus\{0\})$, and by \eqref{eq:diag-S-symbol},
\begin{align*}
\vartheta_1s^{\rm diag}_{i,h}=-\frac{\vartheta_1}{2|\xi|}+O_{C^\infty}(h^2).
\end{align*}
Since $\vartheta_1=1$ near $\Lambda_S$, the limit equals $-1/(2|\nabla S(\tilde y)|)$ at
$(\tilde y,\nabla S(\tilde y))$, $\tilde y\in K_A$. Hence, in $L^2(\mathcal U)$,
\begin{align*}
h^{-2}\Sop_{ii,h}\psi_h
=e^{iS/h}\Bigl[-\frac{A_h}{2|\nabla S|}+hB_h\Bigr]+O(h^2).
\end{align*}
In both cases $(B_h)$ is bounded in $C_c^\infty$ with supports
in $K_A$, and the remainders, uniform on the bounded set $\mathcal U$, are remainders in
$L^2(\mathcal U)$.
The \emph{diagonal blocks of the Neumann--Poincar\'e operator} can be dealt with using \eqref{eq:diag-K-action}: $K^*_{ii,h}\psi_h=O(h^2)$ in $L^2(\mathcal U)$.
Replacing $t_0$ by its corresponding $\tilde y,\tilde y$ diagonal restriction given by \eqref{eq:k0} and  \eqref{eq:a0} gives the result.
\end{proof}

\paragraph*{Spatial tails.}
All the previous estimates hold in $L^2 (\mathcal{U})$. In the following paragraph we estimate the remainders in $L^2(\R^2\setminus\mathcal{U})$.
\begin{lemma}[Spatial tail]\label{lem:spatial-tail}
We have
\begin{align}\label{eq:spatial-tail}
\|K_h^*\psi_h\|_{L^2(\R^2\setminus\mathcal U)}=O(h^\infty).
\end{align}
The same estimate holds blockwise.
\end{lemma}
\begin{proof}
The proof is a non-stationary phase argument. For $\tilde y\notin\mathcal U$, the point
$\tilde y$ is at distance at least $\dist(K_A,\R^2\setminus\mathcal U)>0$ from the support of
$\psi_h$, so the kernel $K^*_{ij,h}(\tilde y,\cdot)$ of each block is smooth there, with
derivatives bounded uniformly in $\tilde y$ and $h$. Since $\nabla S\ne0$ on $K_A$, repeated
integrations by parts against $e^{iS/h}$ give $|K_h^*\psi_h(\tilde y)|\le C_Nh^N$ for every
$N$. As $K_h^*\psi_h$ vanishes outside the disc $\{|\tilde y|\le r_0/h\}$, of area
$O(h^{-2})$, the $L^2$ norm loses only one power of $h$. The details are given in
Appendix~\ref{app:spatial-tail}.

\end{proof}

\section{Construction of the quasimodes}
\label{sec:quasimodes}
We are now ready to construct a quasimode for the Neumann--Poincar\'e operator for the $\mathcal{H}^*$ topology.
The starting point is \eqref{eq:Kh-wkb-action}:
\begin{align*}
 K_h^*\psi_h
 &=e^{iS/h}\bigl[k_0(\tilde y,\nabla S)A_h+hB_h^K\bigr]+O(h^2).
 \end{align*}
The first step is to solve the eikonal equation for the phase function $S$. Indeed, for $\lambda\in(0,1/2)$ and $v_-=\tfrac1{\sqrt2}(1,-1)^T:$
\begin{align}\label{eq:eikonal}
k_0\bigl(\tilde y,\nabla S\bigr)v_-=\lambda v_-
\iff
\tfrac12e^{-2\Ht|\nabla S|}=\lambda
\iff
|\nabla S|=\frac 1{2\Ht} \log \frac{1}{2\lambda}.
\end{align}
\subsection{Resonant branch and eikonal equation}

\begin{lemma}[Local solutions of the eikonal equation]\label{lem:eikonal}
For every $\tilde y_0\in\R^2$ and every unit vector $e\in\R^2$, there exist an open
neighbourhood $\mathcal V$ of $\tilde y_0$ and $s\in C^\infty(\mathcal V;\R)$ such that
\begin{align*}
|\nabla s|=\frac1{2\Ht}\quad\text{on }\mathcal V,\qquad
\nabla s(\tilde y_0)=\frac{e}{2\Ht(\tilde y_0)} .
\end{align*}
For every $\lambda\in(0,\frac12)$, $S=\log\frac1{2\lambda}\,s$ then solves \eqref{eq:eikonal}
on $\mathcal V$.
\end{lemma}
\begin{proof}
We apply \cite[Thm.~6.4.5]{hormander2015analysis1} with $n=2$. Let $e^\perp$ be a unit vector
orthogonal to $e$, and use the coordinates $x=(x_1,x_2)$ defined by
$\tilde y=\tilde y_0+x_1e^\perp+x_2e$. In these coordinates the equation
$|\nabla s|=1/(2\Ht)$ reads $p(x,\partial_xs)=0$, with
\begin{align*}
p(x,\xi):=|\xi|^2-\bigl(2\Ht(\tilde y_0+x_1e^\perp+x_2e)\bigr)^{-2},
\end{align*}
which is real and smooth on $\R^2\times\R^2$. Let $\eta:=(0,1/(2\Ht(\tilde y_0)))$ and
$\psi:=0$ on $\R$. Then
\begin{align*}
p(0,\eta)=0,\qquad
\frac{\partial p}{\partial\xi_2}(0,\eta)=2\eta_2\ne0,\qquad
\psi'(0)=0=\eta_1 .
\end{align*}
The theorem gives a real solution $s$ of $p(x,\partial_xs)=0$ in a neighbourhood of $x=0$,
with $s(x_1,0)=0$ and $\partial_xs(0)=\eta$, that is,
$\nabla s(\tilde y_0)=e/(2\Ht(\tilde y_0))$. This solution is smooth: in the proof of the
theorem, the graph of $\partial_xs$ is the image of a smooth initial curve under the Hamilton
flow of $p$, which is smooth.
\end{proof}
An explicit solution, smooth on $\R^2$ minus two points and with $\tilde y_0=0$, is given in
Appendix~\ref{app:eikonal}.

\subsection{\texorpdfstring{$L^2$}{} quasimode}
Once the existence of a solution for the eikonal equation is obtained, Corollary~\ref{cor:rescaled-wkb-action} and the spatial tail estimate allow us to construct the $L^2$ quasimode.  First, we show that the family of functions $\psi_h=Ae^{iS/h}v_-$ is a quasimode for $K_h^*$ for the $L^2$ norm on the cap.

\begin{proposition}\label{prop:L2-quasimode}
Let $S$ be a solution of \eqref{eq:eikonal} on $\mathcal V$, $A\in C_c^\infty(\mathcal V)$
and $\psi_h=Ae^{iS/h}v_-$. Then
\begin{align}\label{eq:L2-residual}
(K_h^*-\lambda)\psi_h=h\,e^{iS/h}B_h^K+R_h^K,
\qquad
\|R_h^K\|_{L^2}=O(h^2),
\end{align}
where $(B_h^K)$ is bounded in $C_c^\infty(\mathcal V;\C^2)$ and
$\supp B_h^K\subset\supp A$.
\end{proposition}

\begin{proof}
The proof is a direct consequence of Corollary~\ref{cor:rescaled-wkb-action},  Lemma~\ref{lem:spatial-tail} and the fact that the phase satisfies the eikonal equation.

Fix an open set $\mathcal U$ with $\supp A\subset\mathcal U\Subset\mathcal V$. By
\eqref{eq:eikonal}, $|\nabla S|>0$ on $\overline{\mathcal U}$, so the assumptions of
section \ref{sec:microlocalisation} hold with $A_h=Av_-$ and $K_A=\supp A$.
Corollary~\ref{cor:rescaled-wkb-action} gives, in $L^2(\mathcal U)$,
\begin{align*}
K_h^*\psi_h=e^{iS/h}\bigl[k_0(\tilde y,\nabla S)Av_-+hB_h^K\bigr]+O(h^2),
\end{align*}
and $k_0(\tilde y,\nabla S)v_-=\lambda v_-$ by \eqref{eq:eikonal}.
Hence $R_h^K:=(K_h^*-\lambda)\psi_h-h\,e^{iS/h}B_h^K$ is $O(h^2)$ in $L^2(\mathcal U)$. On
$\R^2\setminus\mathcal U$, $\psi_h$ and $B_h^K$ vanish, so $R_h^K=K_h^*\psi_h$ there, which
is $O(h^\infty)$ in $L^2$ by Lemma~\ref{lem:spatial-tail}.
\end{proof}

\subsection{Plemelj norm}
The non-trivial step is to show that the quasi-mode family constructed above is also a quasi-mode family for the $\mathcal{H}^*$ topology.  To pass from the $L^2$ estimate \eqref{eq:L2-residual} to the norm of $\mathcal H^*_\delta$,
we first compute the Plemelj norm of a WKB state.
\begin{lemma}\label{lem:plemelj-wkb}Let $S\in C^\infty(\mathcal U;\R)$ satisfy
$\inf_K|\nabla S|>0$.
Let $(B_h)$ be uniformly bounded in
$C_c^\infty(\mathcal U;\C^2)$, with
$\bigcup_h\supp B_h\subset K\Subset\mathcal U$.  Let $f_h=B_he^{iS/h}$,
$\phi_h=V_h^{-1}f_h$. Then
\begin{align}\label{eq:plemelj-wkb}
\|\phi_h\|_*^2=-h^2\int_{\R^2}\bigl\langle s_0(\tilde y,\nabla S)B_h,B_h\bigr\rangle\,\dd\tilde y+O(h^3).
\end{align}
\end{lemma}

\begin{proof}
We write $\|\phi_h\|_*^2$ as the quadratic form $-\langle\Sop_hf_h,f_h\rangle_{L^2}$ and
expand $\Sop_hf_h$ with Corollary~\ref{cor:rescaled-wkb-action}. For $h$ small, $K\subset\{|\tilde y|\le r_1/h\}$,
so $\chi_{\rm cap}\phi_h=\phi_h$. Since $V_h$ is unitary, \eqref{eq:Kh-Sh} gives
\begin{align*}
\|\phi_h\|_*^2=-\langle\Sop_\delta\phi_h,\phi_h\rangle_{L^2(\Gamma_\delta)}
=-\langle\Sop_hf_h,f_h\rangle_{L^2}
=-h^2\langle h^{-2}\Sop_hf_h,f_h\rangle_{L^2(\mathcal U)} ,
\end{align*}
where the last equality uses $\supp f_h\subset\mathcal U$. By \eqref{eq:Sh-wkb-action}
applied to $\psi_h=f_h$, in $L^2(\mathcal U)$,
\begin{align*}
h^{-2}\Sop_hf_h=e^{iS/h}\bigl[s_0(\tilde y,\nabla S)B_h+hC_h\bigr]+O(h^2),
\end{align*}
with $(C_h)$ bounded in $C_c^\infty(\mathcal U;\C^2)$. We pair this with
$f_h=B_he^{iS/h}$: since $S$ is real, the phases cancel, and since $(B_h)$ and $(C_h)$ are
bounded in $L^2$,
\begin{align*}
\langle h^{-2}\Sop_hf_h,f_h\rangle_{L^2(\mathcal U)}
=\int_{\R^2}\bigl\langle s_0(\tilde y,\nabla S)B_h,B_h\bigr\rangle\,\dd\tilde y+O(h).
\end{align*}
Multiplying by $-h^2$ gives \eqref{eq:plemelj-wkb}.
\end{proof}
The Plemelj norm is controlled by the $L^2$ norm, uniformly in $\delta$.
This converts the
$L^2$ remainder of \eqref{eq:L2-residual} into a remainder in $\mathcal H^*_\delta$.
\begin{lemma}[Uniform bound]\label{lem:S-uniform}
For every $\delta>0$, we have
\begin{align*}
\|\Sop_\delta\|_{L^2(\Gamma_\delta)\to L^2(\Gamma_\delta)}\le R_1+R_2 .
\end{align*}
Consequently, $\|f\|_*\le(R_1+R_2)^{1/2}\|f\|_{L^2(\Gamma_\delta)}$ for
$f\in L^2(\Gamma_\delta)$, and $\|V_h^{-1}g\|_*\le(R_1+R_2)^{1/2}\|g\|_{L^2}$ for
$g\in L^2(\R^2;\C^2)$ supported in $\{|\tilde y|\le r_0/h\}$.
\end{lemma}

\begin{proof}
For each sphere $\Gamma_j$,
\[
\int_{\Gamma_j}
\frac{\dd\sigma(x')}{4\pi|x-x'|}
=\frac{R_j^2}{\max(R_j,|x-c_j|)}
\le R_j.
\]
The Schur test gives
$\|\Sop_\delta\|_{L^2\to L^2}\le R_1+R_2$.
The remaining estimates follow from the
definition of the Plemelj norm and the
$L^2$ isometry of $V_h$.
\end{proof}
The operator $K_h^*$ only sees $\chi_{\rm cap}K_\delta^*\varphi_h$. The remaining part of
$K_\delta^*\varphi_h$, away from the contact region, is negligible.
\begin{lemma}[Off-cap tail]\label{lem:offcap-tail}
Let $\psi_h$ be as in Proposition~\ref{prop:L2-quasimode} and $\varphi_h=V_h^{-1}\psi_h$. Then
\begin{align*}
\|(1-\chi_{\rm cap})K_\delta^*\varphi_h\|_{L^2(\Gamma_\delta)}
+\|(1-\chi_{\rm cap})K_\delta^*\varphi_h\|_*=O(h^\infty).
\end{align*}
\end{lemma}
\begin{proof}
For $x\in\Gamma_\delta$,
\begin{align*}
K_\delta^*\varphi_h(x)=\int_{\Gamma_\delta}K_\delta^*(x,x')\,\varphi_h(x')\,\dd\sigma(x') .
\end{align*}
We bound this integral for the evaluation points $x\in\supp(1-\chi_{\rm cap})$; only the
integration points $x'\in\supp\varphi_h$ contribute. The proof rests on the separation of
these two sets, uniformly in $h$; the conclusion is then the integration by parts of
Lemma~\ref{lem:spatial-tail}.

Let $x\in\Gamma_i\cap\supp(1-\chi_{\rm cap})$ and
$x'=x_j(h\tilde y')\in\supp\varphi_h$, with $\tilde y'\in\supp A$
(Figure~\ref{fig:offcap}). Then
\begin{align*}
|x-x_i(0)|\ge r_1,\qquad|x_i(0)-x_j(0)|\le h^2,\qquad|x'-x_j(0)|\le Ch .
\end{align*}
The first bound holds because $r_1<R_i$: the points of $\Gamma_i$ at distance less than
$r_1$ from $x_i(0)$ lie in $x_i(\{|y|<r_1\})$, where $\chi_{\rm cap}=1$. Hence, for $h$
small,
\begin{align*}
|x-x'|\ge r_1-h^2-Ch\ge r_1/2 .
\end{align*}

\begin{figure}
\centering
\includegraphics[width=0.8\linewidth]{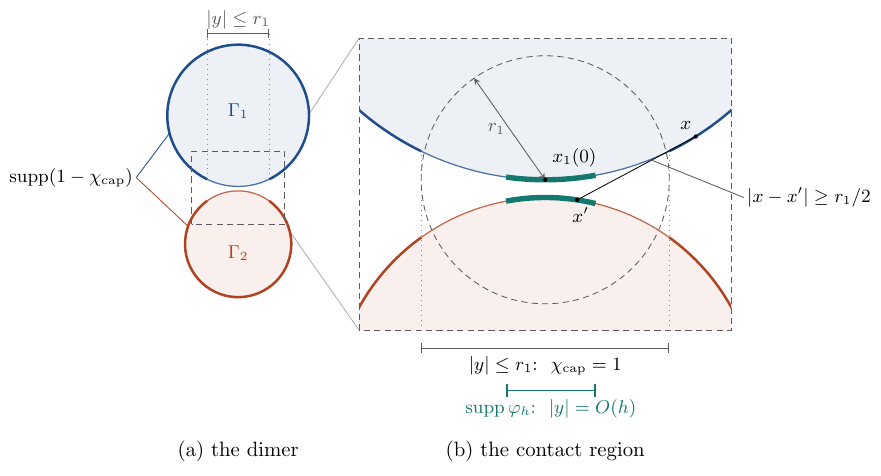}
\caption{The supports in the proof of Lemma~\ref{lem:offcap-tail}.}
\label{fig:offcap}
\end{figure}

By Definition~\ref{def:Vh}, the integral reads, in the variable $\tilde y'$,
\begin{align*}
K_\delta^*\varphi_h(x)
&=h\sum_{j=1,2}(v_-)_j\int_{\R^2}b_{j,h}(x,\tilde y')\,e^{iS(\tilde y')/h}\,\dd\tilde y',\\
b_{j,h}&:=K_\delta^*\bigl(x,x_j(h\tilde y')\bigr)J_j(\tilde y')^{1/2}A(\tilde y').
\end{align*}
Since the derivatives of $K_\delta^*(x,x')$ in $x'$ are bounded on $\{|x-x'|\ge r_1/2\}$,
\begin{align*}
\bigl|\partial_{\tilde y'}^\alpha b_{j,h}(x,\tilde y')\bigr|\le C_\alpha,
\end{align*}
with $C_\alpha$ independent of $h$ and of $x\in\supp(1-\chi_{\rm cap})$. Since
$\nabla S\ne0$ on $\supp A$, $N$ integrations by parts with $\mathcal D_h^S$ give
\begin{align*}
|K_\delta^*\varphi_h(x)|\le C_Nh^{N+1},\qquad x\in\supp(1-\chi_{\rm cap}).
\end{align*}
This gives the estimate in $L^2(\Gamma_\delta)$, and the estimate in $\|\cdot\|_*$ follows
from Lemma~\ref{lem:S-uniform}.
\end{proof}

\subsection{Proofs of Theorem~\ref{thm:A} and Corollary~\ref{cor:B}}
We are now ready to prove the main theorem.
\begin{proof}[Proof of Theorem~\ref{thm:A}]
We compute $\|\varphi_h\|_*$ with Lemma~\ref{lem:plemelj-wkb}, then split
$(K^*_\delta-\lambda)\varphi_h$ into three terms, each estimated in $\|\cdot\|_*$ by one of
the preceding lemmas. We fix an open set $\mathcal U$ with
$\supp A\subset\mathcal U\Subset\mathcal V$, as in the proof of
Proposition~\ref{prop:L2-quasimode}.

By \eqref{eq:eikonal}, $e^{-2\Ht|\nabla S|}=2\lambda$, so \eqref{eq:symbol-branches} gives
\begin{align*}
-\bigl\langle s_0(\tilde y,\nabla S)v_-,v_-\bigr\rangle
=\frac{1-e^{-2\Ht|\nabla S|}}{2|\nabla S|}=\frac{1-2\lambda}{2|\nabla S|} .
\end{align*}
Lemma~\ref{lem:plemelj-wkb} with $B_h=Av_-$ then gives $\|\varphi_h\|_*^2=h^2C_A+O(h^3)$ with $$
C_A=\int_{\mathbb R^2}
\frac{1-2\lambda}{2|\nabla S(\tilde y)|}
|A(\tilde y)|^2\,\mathrm d\tilde y.$$
Since $A\not\equiv0$ and $\lambda<\frac12$, we have $C_A>0$, hence
$\|\varphi_h\|_*=h\sqrt{C_A}\,(1+O(h))$.

For $h$ small, $\chi_{\rm cap}\varphi_h=\varphi_h$, so
$\chi_{\rm cap}K^*_\delta\varphi_h=V_h^{-1}K_h^*\psi_h$ by \eqref{eq:Kh-Sh}. With
\eqref{eq:L2-residual}, this gives
\begin{align*}
(K^*_\delta-\lambda)\varphi_h
=h\,V_h^{-1}\bigl(e^{iS/h}B_h^K\bigr)+V_h^{-1}R_h^K+(1-\chi_{\rm cap})K^*_\delta\varphi_h .
\end{align*}
Lemma~\ref{lem:plemelj-wkb}, applied to $B_h=B_h^K$, gives
$\|V_h^{-1}(e^{iS/h}B_h^K)\|_*=O(h)$, so the first term is $O(h^2)$ in $\|\cdot\|_*$.
Lemma~\ref{lem:S-uniform} gives
$\|V_h^{-1}R_h^K\|_*\le(R_1+R_2)^{1/2}\|R_h^K\|_{L^2}=O(h^2)$. The third term is
$O(h^\infty)$ by Lemma~\ref{lem:offcap-tail}. Hence
\begin{align*}
\|(K^*_\delta-\lambda)\varphi_h\|_*=O(h^2),
\qquad
\|(K^*_\delta-\lambda)q_h\|_*
=\frac{\|(K^*_\delta-\lambda)\varphi_h\|_*}{\|\varphi_h\|_*}=O(h)=O(\sqrt\delta) .
\end{align*}
\end{proof}

\begin{remark}\label{rem:no-margin}
The second-order expansion \eqref{eq:L2-residual} is needed. For a WKB state $f_h$,
Lemma~\ref{lem:plemelj-wkb} gives $\|V_h^{-1}f_h\|_*=O(h)$, whereas for a general $g$ bounded
in $L^2$, Lemma~\ref{lem:S-uniform} only gives $\|V_h^{-1}g\|_*=O(1)$. Since
$\|\varphi_h\|_*$ is of order $h$, a remainder $R_h^K=O(h)$ in $L^2$ would only yield
$\|(K^*_\delta-\lambda)q_h\|_*=O(1)$.
\end{remark}

\begin{remark}[$\lambda<0$]\label{rem:branch}
For $\lambda\in(-\frac12,0)$, the same proof applies with $v_+$ in place of $v_-$ and
$|\lambda|$ in place of $\lambda$ in \eqref{eq:eikonal-intro}. Indeed, by
\eqref{eq:symbol-branches}, if $\frac12e^{-2\Ht|\nabla S|}=|\lambda|$, then
\begin{align*}
k_0(\tilde y,\nabla S)v_+=\lambda v_+,
\qquad
-\bigl\langle s_0(\tilde y,\nabla S)v_+,v_+\bigr\rangle=\frac{1+2|\lambda|}{2|\nabla S|}>0 .
\end{align*}
\end{remark}

\begin{proof}[Proof of Corollary~\ref{cor:B}]
Both statements follow from Theorem~\ref{thm:A} and from the self-adjointness of
$K^*_\delta$ on $\mathcal H^*_\delta$ (Theorem~\ref{thm:plemelj}).

\textup{(i)} We first show that every $q\in\mathcal H^*_\delta$ with $\|q\|_*=1$ satisfies
\begin{align*}
\dist\bigl(\lambda,\sigma(K^*_\delta)\bigr)\le\|(K^*_\delta-\lambda)q\|_* .
\end{align*}
If $\lambda\in\sigma(K^*_\delta)$ there is nothing to prove. Otherwise, since $K^*_\delta$
is self-adjoint, the spectral theorem \cite[chapter 7]{ReedSimon1} gives
$\|(K^*_\delta-\lambda)^{-1}\|=\dist(\lambda,\sigma(K^*_\delta))^{-1}$, and
$1=\|q\|_*\le\|(K^*_\delta-\lambda)^{-1}\|\,\|(K^*_\delta-\lambda)q\|_*$.
Let now $\lambda\in(0,\frac12)$. Lemma~\ref{lem:eikonal} provides an open set $\mathcal V$
and a solution $S$ of \eqref{eq:eikonal-intro} on $\mathcal V$. We take
$A\in C_c^\infty(\mathcal V)$, $A\not\equiv0$, and $q=q_h$ as in Theorem~\ref{thm:A}, which
gives $\dist(\lambda,\sigma(K^*_\delta))\le\|(K^*_\delta-\lambda)q_h\|_*=O(\sqrt\delta)$.
For $\lambda\in(-\frac12,0)$, we use Remark~\ref{rem:branch} instead.

\textup{(ii)} By Theorem~\ref{thm:plemelj},
$\sigma(K^*_\delta)\subset[-\frac12,\frac12]$, so
\begin{align*}
d_{\rm H}\bigl(\sigma(K^*_\delta),[-\tfrac12,\tfrac12]\bigr)
=\sup_{\mu\in[-\frac12,\frac12]}\dist\bigl(\mu,\sigma(K^*_\delta)\bigr) .
\end{align*}
Applying the first point to the finite family $\lambda_k^{(n)}=-1/2 + k/(2n+1)$ for $1\leq k \leq 2n+1$ for n large enough immediately gives the result.
\end{proof}

\section{Field in the gap}
\label{sec:gap-field}
In this section we prove Theorem~\ref{thm:C}. We first replace the quasimode $q_h$ by a
finite combination $\Phi_h$ of eigenfunctions of $K^*_\delta$ with eigenvalues close to
$\lambda$, then show that the field of the quasimode is $O(h^\infty)$ outside the gap
region, and finally deduce that the energy of the field generated by $\Phi_h$ concentrates
in the gap, which gives the lower bound in $L^\infty$.
\subsection{Spectral packet}
\begin{proposition}\label{prop:spectral-packet}
Let $q_h$ be the quasimode of Theorem~\ref{thm:A}, so that $\|q_h\|_*=1$ and
$\varepsilon_h:=\|(K^*_\delta-\lambda)q_h\|_*=O(h)$. Let $(\omega_h)$ be such that
$\varepsilon_h\ll\omega_h\ll1$, and let
\begin{align*}
P_h:=\mathbf 1_{[\lambda-\omega_h,\lambda+\omega_h]}(K^*_\delta),\qquad
\Phi_h:=\frac{P_hq_h}{\|P_hq_h\|_*},
\end{align*}
where $P_h$ is the spectral projector of $K^*_\delta$ on
$[\lambda-\omega_h,\lambda+\omega_h]$ \cite[chapter 7]{ReedSimon1}. Then, for $h$ small
enough that $\varepsilon_h<\omega_h<\lambda$, $\Phi_h$ is well defined and
\begin{gather*}
\|P_hq_h-q_h\|_*\le\frac{\varepsilon_h}{\omega_h},\qquad
\|\Phi_h-q_h\|_*\le\frac{2\varepsilon_h}{\omega_h}=o(1),\\
P_h\Phi_h=\Phi_h,\qquad
\|(K^*_\delta-\lambda)\Phi_h\|_*\le\omega_h,\qquad
\operatorname{rank}P_h<\infty .
\end{gather*}
\end{proposition}

\begin{proof}
By Theorem~\ref{thm:plemelj},  $\mathcal H^*_\delta$ has an orthonormal basis $(e_k)$ of
eigenvectors, $K^*_\delta e_k=\mu_ke_k$.  Denote by $P_h$  the
orthogonal projector onto the closed span of $\{e_k:\ |\mu_k-\lambda|\le\omega_h\}$. For
every $q\in\mathcal H^*_\delta$,
\begin{align*}
\|(K^*_\delta-\lambda)q\|_*^2
=\sum_k|\mu_k-\lambda|^2\,|\langle q,e_k\rangle_*|^2
\ge\omega_h^2\sum_{|\mu_k-\lambda|>\omega_h}|\langle q,e_k\rangle_*|^2
=\omega_h^2\,\|(I-P_h)q\|_*^2 .
\end{align*}
With $q=q_h$, this is the first bound. Since $\|q_h\|_*=1$, it gives
$1-\varepsilon_h/\omega_h\le\|P_hq_h\|_*\le1$. Hence $P_hq_h\ne0$, and
\begin{align*}
\|\Phi_h-q_h\|_*\le\|\Phi_h-P_hq_h\|_*+\|P_hq_h-q_h\|_*
=\bigl(1-\|P_hq_h\|_*\bigr)+\|P_hq_h-q_h\|_*\le\frac{2\varepsilon_h}{\omega_h} .
\end{align*}
Since $\Phi_h$ lies in the range
of $P_h$,  $P_h\Phi_h=\Phi_h$ and  since $\|\Phi_h\|_*=1$,
\begin{align*}
\|(K^*_\delta-\lambda)\Phi_h\|_*^2
=\sum_{|\mu_k-\lambda|\le\omega_h}|\mu_k-\lambda|^2\,|\langle\Phi_h,e_k\rangle_*|^2
\le\omega_h^2 .
\end{align*}
Finally, $K^*_\delta$ is compact, so it has finitely many eigenvalues, counted with
multiplicity, outside any neighbourhood of $0$. Since $\omega_h<\lambda$, the interval
$[\lambda-\omega_h,\lambda+\omega_h]$ does not contain $0$, hence
$\operatorname{rank}P_h<\infty$.
\end{proof}

\subsection{Localization of the exterior field}

\begin{lemma}\label{lem:gap-localization}
Let $\varphi_h$ be as in Theorem~\ref{thm:A}, let $\mathcal U$ be a bounded open set with
$\supp A\subset\mathcal U\Subset\mathcal V$, and let
$E_\delta:=\R^3\setminus\overline{D_\delta}$. Then
\begin{align*}
\|\nabla\Sop_\delta[\varphi_h]\|_{L^2(E_\delta\setminus\Omega_{\rm gap}(h))}=O(h^\infty).
\end{align*}
\end{lemma}

\begin{proof}
Set $d(x):=\dist(x,\supp\varphi_h)$ and $$\rho:=\dist(\supp A,\R^2\setminus\mathcal U)>0.$$
For some $c_0>0$ independent of $h$, the geometry
of the facing caps gives, for $h$ sufficiently small,
$$E_\delta\cap\bigl(h\mathcal U\times(-c_0,c_0)\bigr)
\subset\Omega_{\rm gap}(h).$$
Since $\supp\varphi_h\subset
h\supp A\times[-Ch^2,Ch^2]$, it follows that
\begin{align}
d(x)&\ge\min(h\rho,c_0-Ch^2)\ge ch,
\qquad
x\in E_\delta\setminus\Omega_{\rm gap}(h).
\end{align}
We refer to Figure  \ref{fig:gaploc} for an illustration.

\begin{figure}
\centering
\includegraphics[width=0.5\linewidth]{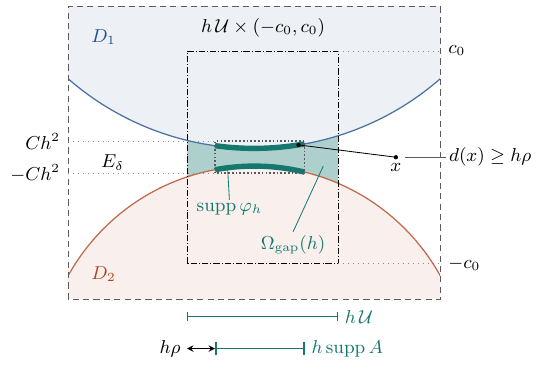}
\caption{The bound $d(x)\ge\min(h\rho,\,c_0-Ch^2)$ in the proof of
Lemma~\ref{lem:gap-localization}.}
\label{fig:gaploc}
\end{figure}

By Definition~\ref{def:Vh},
\begin{align*}
\nabla\Sop_\delta[\varphi_h](x)
=h\sum_{j=1}^2(v_-)_j
\int_{\R^2}
b_{j,h}(x,\tilde y')e^{iS(\tilde y')/h}
\,\dd\tilde y',
\end{align*}
where
$$b_{j,h}(x,\tilde y')
=\nabla G(x-x_j(h\tilde y'))
J_j(\tilde y')^{1/2}A(\tilde y').$$
Since $\nabla G$ is homogeneous of degree $-2$
and $h/d(x)\le C$,$$|\partial_{\tilde y'}^\beta b_{j,h}(x,\tilde y')|
\le C_\beta d(x)^{-2}.$$
As $|\nabla S|>0$ on $\supp A$, repeated integration
by parts yields
$$|\nabla\Sop_\delta[\varphi_h](x)|
\le C_Nh^{N+1}d(x)^{-2}.$$

Finally, $\supp\varphi_h\subset B(0,Ch)$ implies
$$\int_{\{d\ge ch\}}d(x)^{-4}\,\dd x
\le \frac{C}{h}.$$
Consequently,$$\|\nabla\Sop_\delta[\varphi_h]\|_{
L^2(E_\delta\setminus\Omega_{\rm gap}(h))}^2
\le C_Nh^{2N+1}=O(h^\infty).$$
\end{proof}

\subsection{Proof of Theorem~\ref{thm:C}}

Let $u_h=\Sop_\delta[\Phi_h]$. We compute the energy of $u_h$ in the exterior domain
$E_\delta$ and show that the part outside $\Omega_{\rm gap}(h)$ is negligible.  The $L^\infty$ lower bound is obtained by  comparing the remaining energy with the volume of $\Omega_{\rm gap}(h)$.

By Proposition~\ref{prop:spectral-packet}, $\Phi_h$ is a finite combination of
eigenfunctions of $K^*_\delta$ with eigenvalues in $[\lambda-\omega_h,\lambda+\omega_h]$,
$\|\Phi_h\|_*=1$ and $\|\Phi_h-q_h\|_*=o(1)$. Hence
$\langle K^*_\delta\Phi_h,\Phi_h\rangle_*\in[\lambda-\omega_h,\lambda+\omega_h]$, and
\eqref{eq:energy}, \eqref{eq:energy-split} give
\begin{align*}
\int_{\R^3}|\nabla u_h|^2=\|\Phi_h\|_*^2=1,
\qquad
\int_{E_\delta}|\nabla u_h|^2
=\bigl\langle(\tfrac12+K^*_\delta)\Phi_h,\Phi_h\bigr\rangle_*
=\tfrac12+\lambda+O(\omega_h).
\end{align*}

Outside the gap region, we compare $u_h$ with $\Sop_\delta[q_h]$, where
$q_h=\varphi_h/\|\varphi_h\|_*$. By Lemma~\ref{lem:gap-localization} and
$\|\varphi_h\|_*\ge ch$ (Theorem~\ref{thm:A}),
\begin{align*}
\|\nabla\Sop_\delta[q_h]\|_{L^2(E_\delta\setminus\Omega_{\rm gap}(h))}=O(h^\infty),
\end{align*}
and by \eqref{eq:energy},
\begin{align*}
\|\nabla\Sop_\delta[\Phi_h-q_h]\|_{L^2(\R^3)}=\|\Phi_h-q_h\|_*=o(1).
\end{align*}
Hence $\|\nabla u_h\|_{L^2(E_\delta\setminus\Omega_{\rm gap}(h))}=o(1)$. Since
$\Omega_{\rm gap}(h)\subset E_\delta$ and $\omega_h\to0$,
\begin{align*}
\int_{\Omega_{\rm gap}(h)}|\nabla u_h|^2
=\int_{E_\delta}|\nabla u_h|^2-\int_{E_\delta\setminus\Omega_{\rm gap}(h)}|\nabla u_h|^2
\ \longrightarrow\ \tfrac12+\lambda .
\end{align*}

Finally,  since $$\|f\|_{L^\infty(\Omega)}\ge|\Omega|^{-1/2}\|f\|_{L^2(\Omega)}, $$ and
$|\Omega_{\rm gap}(h)|=\delta^2\int_{\mathcal U}2\Ht\,\dd\tilde y\,(1+O(h^2))$ by
\eqref{eq:gap-volume},  we have:
\begin{align*}
\|\nabla u_h\|_{L^\infty(\Omega_{\rm gap}(h))}
\ge\frac1\delta\left(\frac{\frac12+\lambda-o(1)}
{\int_{\mathcal U}2\Ht(\tilde y) \,\dd\tilde y\,(1+O(h^2))}\right)^{1/2}
=\frac{c_{\lambda,\mathcal U}-o(1)}{\delta} .
\end{align*}

\section{Numerical Illustrations}\label{sec:num}

Numerical simulations can be used to illustrate the phenomena predicted by the semiclassical analysis developed above, namely, the densification of the coupled spectrum and the concentration of oscillatory fields near the contact region. Throughout this section, the upper and lower spheres have radii $R_1=1$ and $R_2=0.7$, respectively, and their minimum separation is $\delta$. The spectral computation and field reconstruction are independent: the former approximates eigenvalues of $K_\delta^*$, whereas the latter evaluates the potential and field of a prescribed WKB density. Numerical details and checks are given in Appendix~\ref{sec:num-methods}.

\subsection{Densification of the coupled spectrum} \label{sec:num-spectrum}

\begin{figure}
\centering
\includegraphics[width=0.8\linewidth]{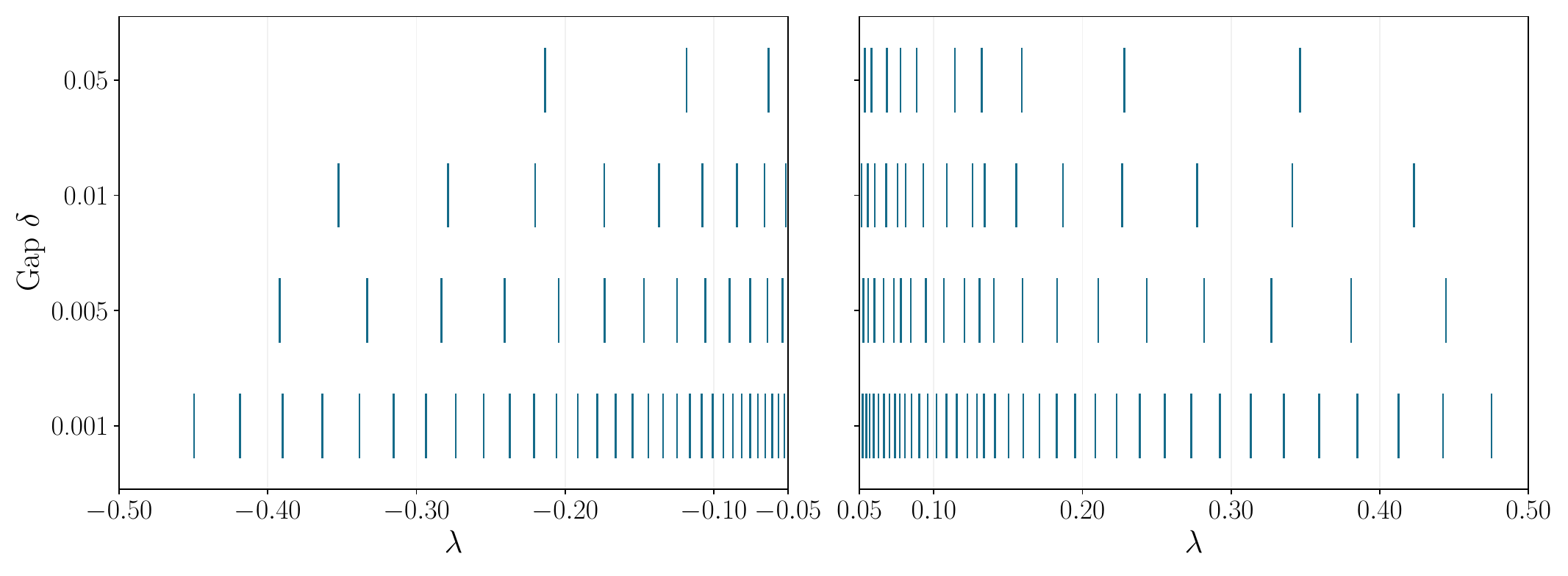}
\caption{Computed eigenvalues of $K_\delta^*$ in the axisymmetric, zero-charge subspace, for $\delta=0.05$, $0.01$, $0.005$, and $0.001$. The displayed intervals are $[-0.5,-0.05]$ and $[0.05,0.5]$.}
\label{fig:num-spectrum}
\end{figure}

Figure~\ref{fig:num-spectrum} shows the coupled spectrum in the axisymmetric sector $m=0$, restricted to densities with zero charge on each sphere. Each vertical mark represents one computed eigenvalue. As $\delta$ decreases, the number of computed eigenvalues in both displayed intervals increases and the extreme values move towards $-1/2$ and $1/2$. For example, the extreme values change from approximately $(-0.21354,0.34646)$ at $\delta=0.05$ to $(-0.44953,0.47513)$ at $\delta=0.001$. The numbers of marks in the negative and positive panels increase from $3$ and $10$ to $31$ and $38$, respectively. The eigenvalues occupy the displayed intervals more densely as the gap closes. This behavior is consistent with Corollary~\ref{cor:B}.

\subsection{Field concentration}\label{sec:num-contact}

\subsubsection{Construction of a WKB-quasimode}
We use the phase $S$ from Appendix~\ref{app:eikonal}, with $\lambda=0.1$ and $v_-=(1,-1)^T/\sqrt2$ in upper/lower order. We set $h=\sqrt\delta$ and choose
\begin{align*}
    A(Y) =
    \begin{cases}
        \exp\{1-[1-|Y|^2/s^2]^{-1}\},&|Y|<s,\\
        0,&|Y|\ge s,
    \end{cases}
    \qquad \text{for} \qquad s=0.65.
\end{align*}
The phase is smooth except at $Y=(\pm a,0)$, where $a=\sqrt{2R_1R_2/(R_1+R_2)}=\sqrt{14/17}$. Thus, the support of $A$ avoids these points and contains the origin. Let $X_{i,h}(Y)$ parametrize the facing cap of sphere $i$, and define $J_{i,h}$ by $d\sigma=h^2J_{i,h}(Y)\,dY$. With $k=|\nabla_Y S|$, we define
\begin{align*}
    N_h^2:=h^2\int\frac{(1-2\lambda)|A|^2}{2k} \dd Y \qquad \text{and} \qquad
    q_i^{\rm raw}(X_{i,h}(Y)):=\frac{(v_-)_i A(Y)e^{iS(Y)/h}}{h\sqrt{J_{i,h}(Y)}N_h}.
\end{align*}
and extend this density by zero outside the caps. We subtract its mean on each sphere and normalize the resulting field energy:
\begin{align*}
    Q_i=\int_{\Gamma_i}q_i^{\rm raw}\,d\sigma,\qquad \widetilde q_i=q_i^{\rm raw}-\frac{Q_i}{4\pi R_i^2},\qquad \mathcal E_h=-\langle\mathcal S_\delta[\widetilde q],\widetilde q\rangle_\Gamma,\qquad q_h=\frac{\widetilde q}{\sqrt{\mathcal E_h}}.
\end{align*}
Consequently, $\int_{\Gamma_i}q_h\,d\sigma=0$. The associated potential and field are $U_h=\mathcal S_\delta[q_h]$ and $E_h=-\nabla U_h$, with $\int_{\mathbb R^3}|E_h|^2\,dx=1$, up to numerical integration errors. No normalization by the field maximum is used, and these fields are constructed directly from the WKB density before the spectral projection in Theorem~\ref{thm:C}.

\subsubsection{Oscillations in the gap region}

\begin{figure}
    \centering
    \includegraphics[width=0.9\linewidth]
    {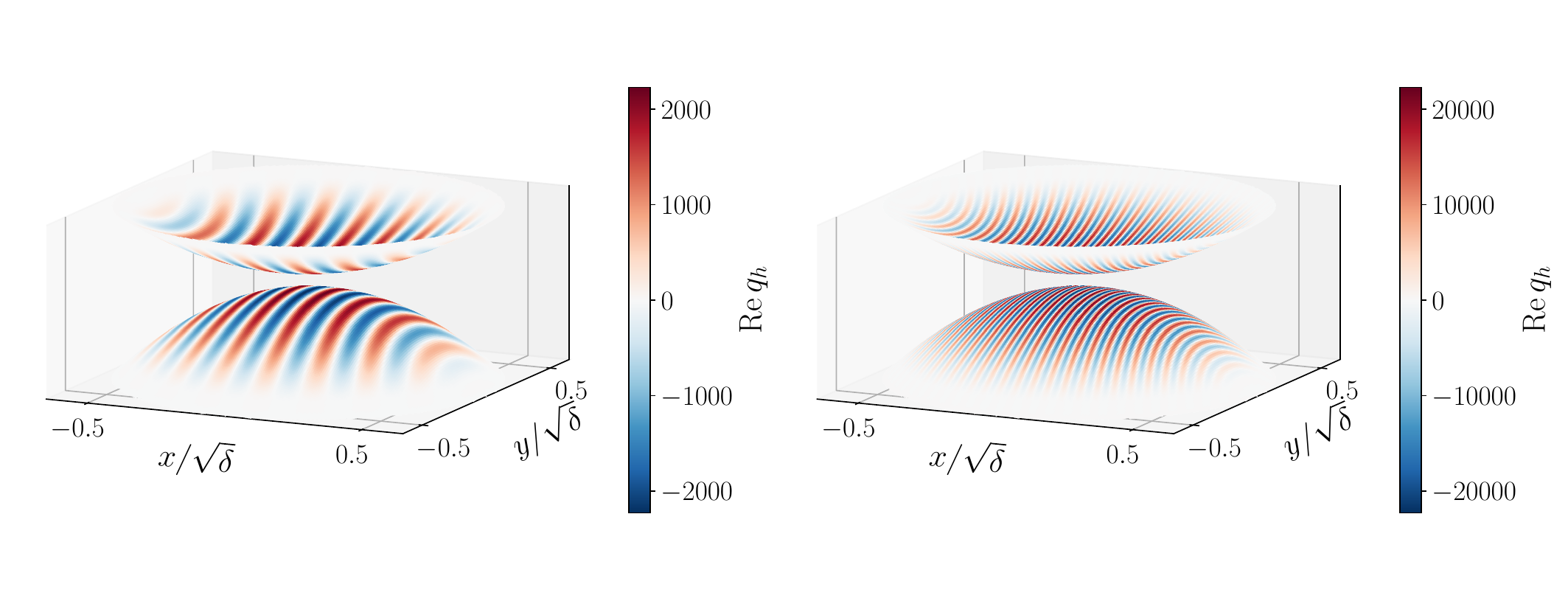}
    \caption{Real part of $q_h$ on the facing spherical caps, for $\delta=10^{-3}$ and $10^{-4}$. The density has zero integral on each sphere and unit total field energy.}
    \label{fig:num-density}
\end{figure}

\begin{figure}
\centering
\includegraphics[width=1\linewidth]{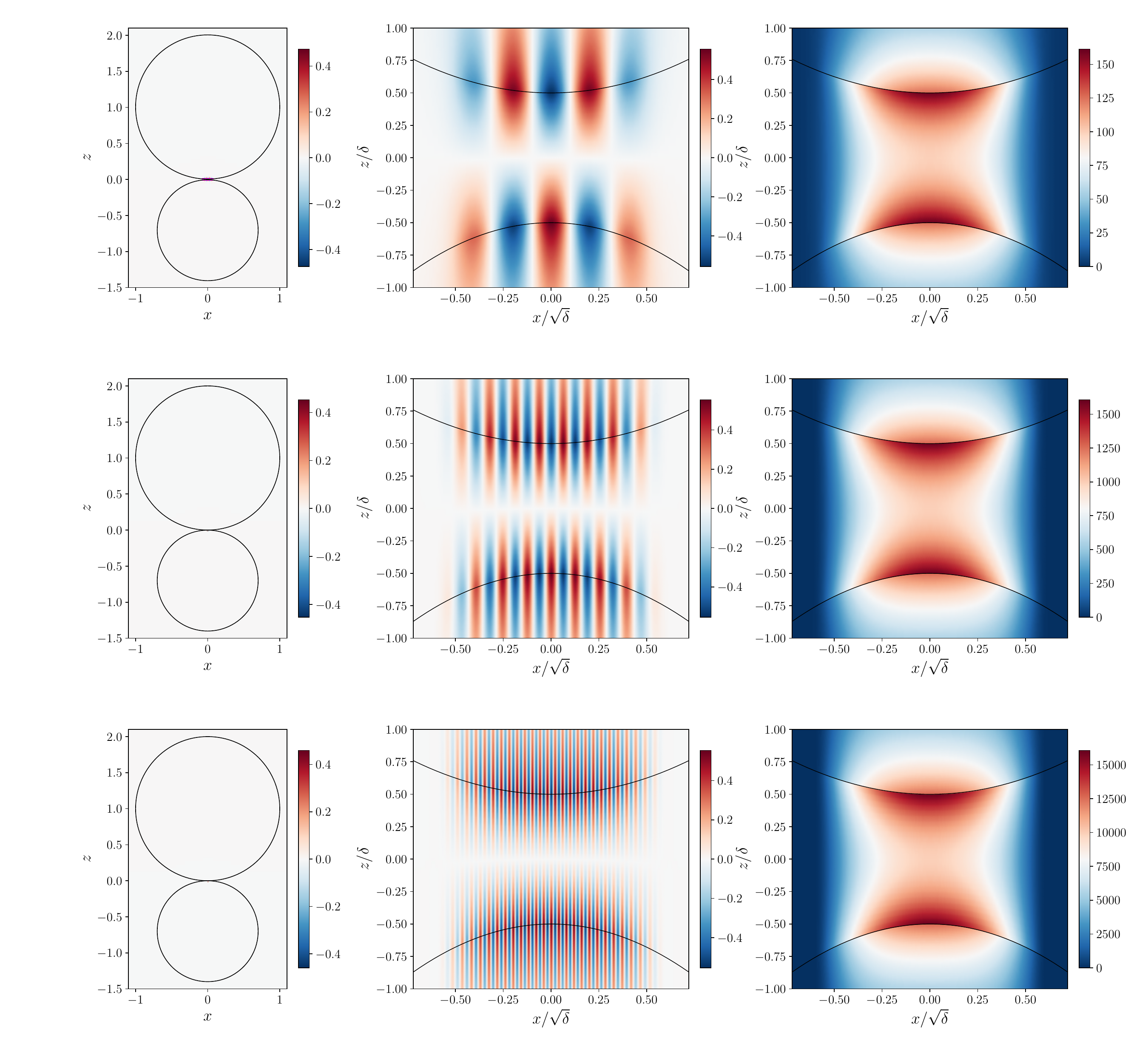}
\caption{Potential and electric-field norm associated with $q_h$. Rows correspond to $\delta=10^{-2}$, $\delta=10^{-3}$ and $10^{-4}$. Left: real potential in physical coordinates, with equal axis scales and the magnified region indicated. Middle and right: $\operatorname{Re}U_h$ and $|E_h|$ in rescaled gap coordinates, including adjacent particle interiors.}
\label{fig:num-phase}
\end{figure}

Figure~\ref{fig:num-density} shows the surface density on the two facing caps. Its real part oscillates rapidly near the contact region, with opposite signs on corresponding points of the two caps. Figure~\ref{fig:num-phase} shows the resulting potential and field. The whole-dimer views locate the concentration region, while the magnified views show the oscillations in the gap and adjacent particle interiors. Since the phase is smooth through the origin and $A(0)\ne0$, the oscillations extend through the central gap. As $\delta$ decreases, they become finer and the field amplitude increases.

\subsection{Component-wise amplification as the gap closes} \label{sec:num-rates}

\begin{figure}[htbp]
\centering
\includegraphics[width=0.5\linewidth,height=0.3\textheight,keepaspectratio]{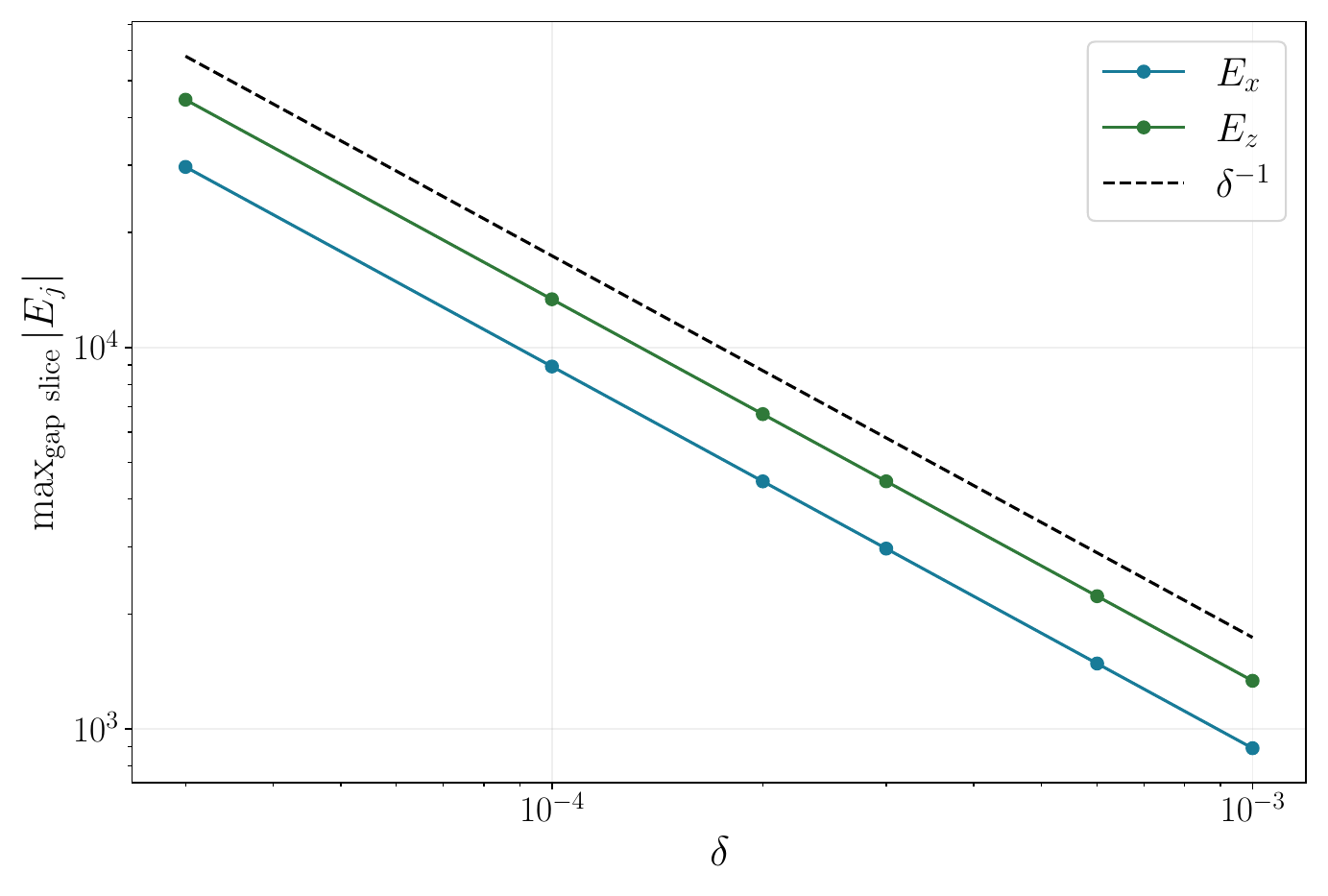}
\caption{Sampled component maxima of the electric field associated with $q_h$, compared with inverse-gap growth.}
\label{fig:num-rates}
\end{figure}

Figure~\ref{fig:num-rates} shows the sampled maximum modulus of the field components on a section of the gap in the plane $y=0$, including the exterior boundary traces, for six values of $\delta$ between $10^{-3}$ and $3\times10^{-5}$. Both $E_x$ and $E_z$ exhibit approximately inverse-gap growth, with $E_z$ having the larger sampled maximum. The selected maxima occur on the contact axis at the facing boundaries. The component $E_y$ vanishes on this plane by symmetry. Fits of the form $M_j(\delta)\approx C_j\delta^{-p_j}$ give $p_x=1.00006$ and $p_z=0.99977$. These observations are consistent with a $\delta^{-1}$ amplification scale for the energy-normalized WKB field and with the concentration mechanism underlying Theorem~\ref{thm:C}.

\section*{Use of AI tools}
Claude (Anthropic; Fable~5.2 and Opus~5.5) was used for literature research, to proofread the manuscript,  and to produce the Tikz code for the illustrative drawings (Figures  \ref{fig:dimere}--\ref{fig:gaploc}).
It was also used to draft  several technical lemmas in section \ref{sec:symbol}, especially in the microlocalization subsection (\ref{sec:microlocalisation}) to adapt the frame so that our non-standard symbols could fit into the classical theory of H\"ormander and Zworski,  which is the core ingredient of Proposition~\ref{prop:wkb-action}.  More precisely, it was used in
\begin{itemize}
\item Lemma \ref{lem:S-diag}  to establish \eqref{eq:diag-S-remainder}
\item Lemma \ref{lem:wkb-wavefront} to extend the wavefront localization argument
\item Lemma \ref{lem:micro-off} to establish the decay estimates with the iterated integration by parts argument
\item Lemma \ref{lem:diag-S-action} to adapt the $L^2$ boundedness argument
\item Proposition \ref{prop:wkb-action} to extend the classical stationary phase argument to the case where the amplitude depends uniformly on $h$
\item Lemma \ref{lem:poisson} to compute the explicit expressions for the Fourier transforms
\item Lemma \ref{lem:eikonal:explicit} to compute the explicit solution to the eikonal equation
\end{itemize}
ChatGPT Astra (OpenAI) was used to write the code of the numerical simulations.  The authors take full responsibility for the accuracy, integrity and originality of the entire publication.

\section*{Declarations}

\begin{itemize}
\item \textbf{Funding.}The work of B. Davies was funded by the Leverhulme Trust through a Research Leadership Award.
\item \textbf{Code availability.} The Python code and numerical data required to reproduce Figures~7--10 are publicly available in the GitHub repository at \url{https://github.com/kgalexopoulos/plasmonic-dimer-spectral-analysis}.
\end{itemize}

\appendix
\section{Layer potentials: notations and useful results}
\label{sec:NP}
We recall here some classical results on layer potentials and on the Neumann--Poincar\'e operator.
They can be found in \cite{KhavinsonPutinarShapiro2007} or in classical books such as \cite{ammari2007polarization,ammari2009layer}.
Let $\Gamma$ be a compact $C^{1,\alpha}$ surface,  and denote the outward normal $\nu$.  The fundamental solution of the Laplacian in three spatial dimensions is
$$G(x,x')=-\dfrac1{4\pi|x-x'|}.$$

Let $D\subset\mathbb R^3$ be a finite union of pairwise disjoint bounded connected domains with $C^{1,\alpha}$ boundaries, where $0<\alpha<1$. Assume that $\mathbb R^3\setminus\overline D$ is connected, and write $\Gamma=\partial D$. The normal vector $\nu$ points from $D$ into its exterior. We use $\langle f,\psi\rangle_\Gamma$ for the Sobolev duality pairing extending $\int_\Gamma f\,\overline{\psi}\dd \sigma$. Let us note that this pairing is linear in its first argument.

\begin{definition}[Layer potentials]\label{def:layer}
For $\varphi\in H^{-1/2}(\Gamma)$, the single-layer potential associated with $\Gamma$ is defined by
\begin{align*}
    \Sop_\Gamma[\varphi](x):=\int_\Gamma G(x,x')\varphi(x')\,\dd\sigma(x'),\quad x\in\R^3,
\end{align*}
and the adjoint Neumann--Poincar\'e operator is defined by
\begin{align*}
    K^*_\Gamma[\varphi](x):=\mathrm{p.v.}\!\int_\Gamma\frac{\langle x-x',\nu_x\rangle}{4\pi|x-x'|^{3}}\, \varphi(x')\,\dd\sigma(x'),\quad x\in\Gamma,
\end{align*}
where $\operatorname{p.v.}$ denotes the Cauchy principal value.
\end{definition}

Across the boundary $\Gamma$, these operators satisfy the jump relations:
\begin{align}\label{eq:jump}
\Sop_\Gamma[\varphi]\big|_+=\Sop_\Gamma[\varphi]\big|_-
\qquad \text{ and } \qquad
\partial_\nu\Sop_\Gamma[\varphi]\big|_\pm=\bigl(\pm\tfrac12 I+K^*_\Gamma\bigr)\varphi,
\end{align}
where we denote the exterior and interior traces by $+$ and $-$, respectively, and we use the same outward normal for both derivatives.

\begin{lemma}[Energy identity]\label{lem:energy}
Let $\varphi\in H^{-1/2}(\Gamma)$, and let $u=\Sop_\Gamma[\varphi]$ be its single-layer potential. The total Dirichlet energy of $u$, including both the interior and exterior of $\Gamma$, satisfies
\begin{align}\label{eq:energy}
    \int_{\R^3}|\nabla u|^{2} = -\bigl\langle\Sop_\Gamma[\varphi],\varphi\bigr\rangle_{\Gamma}.
\end{align}
In particular, the quadratic form on the right is strictly positive for every nonzero density $\varphi$.
\end{lemma}

\begin{proof}
We first assume that $\varphi$ is smooth and set $u=\Sop_\Gamma[\varphi]$. The potential $u$ is harmonic in each connected component of $D$ and in its exterior, and its traces agree across $\Gamma$. Moreover, $u(x)=O(|x|^{-1})$ and $\nabla u(x)=O(|x|^{-2})$ as $|x|\to\infty$.

Let us apply Green's identity in each component of $D$ and in the exterior truncated by a large sphere. The contribution from that sphere tends to zero as its radius tends to infinity. Since the outward normal of the exterior domain on $\Gamma$ is $-\nu$, adding the interior and exterior identities gives
\begin{align*}
    \int_{\mathbb R^3}|\nabla u|^2\dd x = -\int_\Gamma \overline{u}\, \left( \partial_\nu u\big|_+-\partial_\nu u\big|_- \right)\dd \sigma =: -\int_\Gamma[\partial_\nu u]\,\bar u.
\end{align*}
The jump relations \eqref{eq:jump} imply that $[u]=0$ and $[\partial_\nu u]=\varphi$. Since the common boundary trace of $u$ is $\Sop_\Gamma[\varphi]$, we obtain
\begin{align*}
\int_{\mathbb R^3}|\nabla u|^2\,dx
=-\langle \Sop_\Gamma[\varphi],\varphi\rangle_\Gamma.
\end{align*}
The identity extends to arbitrary $\varphi\in H^{-1/2}(\Gamma)$ by approximation with smooth densities and continuity of the single-layer operator and its potential in the energy norm.

Finally, suppose that the energy vanishes, i.e. $\int_{\R^3}|\nabla u|^2=0$. Then $u$ is constant in each connected component of the interior and exterior. Its decay at infinity makes the exterior constant zero. Continuity across $\Gamma$ then makes every interior constant
zero as well. Hence, $u \equiv 0$. The normal-derivative jump relation consequently
gives $\varphi= [\partial_{\nu}u] = 0$. Thus, $-\Sop_\Gamma >0$ for every nonzero density.

\end{proof}

\begin{definition}[Plemelj space]\label{def:plemelj}
The Plemelj space $\mathcal H^*(\Gamma)$ is the Sobolev space $H^{-1/2}(\Gamma)$ equipped with the inner product
\begin{align*}
    \langle\varphi,\psi\rangle_*:=-\langle \Sop_\Gamma[\varphi],\psi\rangle_\Gamma,\qquad \varphi,\psi\in H^{-1/2}(\Gamma).
\end{align*}
The associated norm is denoted by $\|\cdot\|_*$ and satisfies $\|\varphi\|_*^2=-\langle \Sop_\Gamma[\varphi],\varphi\rangle_\Gamma$.
\end{definition}

\begin{remark}
    For each fixed surface $\Gamma$, this norm is equivalent to the usual $H^{-1/2}(\Gamma)$ norm. Consequently, $\mathcal H^*(\Gamma)$ is a Hilbert space with the same underlying elements and topology as $H^{-1/2}(\Gamma)$.
\end{remark}

\begin{theorem}[Symmetrization \cite{KhavinsonPutinarShapiro2007}]\label{thm:plemelj}
Let $K_\Gamma$ denote the operator dual to $K_\Gamma^*$ with respect to the boundary pairing. The single-layer and Neumann--Poincar\'e operators satisfy the symmetrization identity
\begin{align*}
    \Sop_\Gamma K_\Gamma^*=K_\Gamma \Sop_\Gamma.
\end{align*}
The operator $K_\Gamma^*$ is compact and self-adjoint on $\mathcal H^*(\Gamma)$. Under the geometric assumptions stated above, its spectrum is contained in $(-1/2,1/2]$. The eigenvalue $1/2$ has multiplicity equal to the number of connected components of $D$.
\end{theorem}

\begin{remark}
    Since we consider the case of the dimer, the multiplicity of the eigenvalue $1/2$ is two.
\end{remark}

\begin{lemma}[Interior and exterior energy, \cite{KhavinsonPutinarShapiro2007}]\label{lem:energy-split}
Let $\varphi\in H^{-1/2}(\Gamma)$ and set $u=\Sop_\Gamma[\varphi]$. The Dirichlet energies of $u$ in the exterior and interior of $D$ are given, respectively, by
\begin{align}\label{eq:energy-split}
        \int_{\mathbb R^3\setminus\overline D}|\nabla u|^2\dd x&=\left\langle\left(\frac12I+K_\Gamma^*\right)\varphi,\varphi\right\rangle_* \qquad \text{and} \qquad
        \int_D|\nabla u|^2\dd x=\left\langle\left(\frac12I-K_\Gamma^*\right)\varphi,\varphi\right\rangle_*.
\end{align}
\end{lemma}

\begin{proof} The proof is just an adaptation of
\cite[proof of Lemma~4.1]{KhavinsonPutinarShapiro2007}, with
$S^{\rm KPS}=-\Sop_\Gamma$, $K^{*}_{\rm KPS}=2K^*_\Gamma$; only Green's formula and
\eqref{eq:jump} are used on each connected component  of $D=D_1\cup D_2$. The formula is given in $L^2$ but a straightforward density argument extends it to $H^{-1/2}$.
\end{proof}

\section{Fourier transforms of the Poisson kernels}
\label{app:poisson}

\begin{lemma}[Fourier transforms of Poisson kernels]
\label{lem:poisson}
Fix $B\in\mathbb R\setminus\{0\}$ and use the Fourier-transform convention $\widehat f(\xi)=\int_{\mathbb R^2}e^{-iv\cdot\xi}f(v)\dd v$. With this convention, the following identities hold:
\begin{align}
    &\int_{\R^2} \frac{e^{-iv\cdot\xi}}{(|v|^2+B^2)^{1/2}}\,\dd v=\frac{2\pi}{|\xi|}e^{-|B||\xi|}, \label{eq:poisson-1}\\
    &\int_{\R^2} \frac{B e^{-iv\cdot\xi}}{(|v|^2+B^2)^{3/2}}\,\dd v=2\pi\operatorname{sgn}(B)e^{-|B||\xi|}, \label{eq:poisson-2}\\
    &\int_{\R^2} \frac{v e^{-iv\cdot\xi}}{(|v|^2+B^2)^{3/2}}\,\dd v =-2\pi i\frac{\xi}{|\xi|}e^{-|B||\xi|}. \label{eq:poisson-3}
\end{align}
The second identity is an ordinary Fourier-transform identity for an integrable function. The first and third hold in the space $\mathcal S'(\mathbb R^2)$ of tempered distributions, with the third interpreted componentwise. The right-hand sides define locally integrable functions, whose assigned values at $\xi=0$ do not affect the corresponding distributions.
\end{lemma}

\begin{proof}
For $t>0$, the Poisson kernel in $\R^2$ satisfies
\begin{align*}
P_t(v)=\frac{t}{2\pi(|v|^2+t^2)^{3/2}},
\qquad
\widehat P_t(\xi)=e^{-t|\xi|}
\end{align*}
(see \cite[Exercise~2.2.11(b)]{Grafakos2014},
with the Fourier convention adjusted).
Setting $t=|B|$ gives \eqref{eq:poisson-2}.

Moreover,
\begin{align*}
\frac1{(|v|^2+t^2)^{1/2}}
=2\pi\int_t^\infty P_s(v)\,\dd s
\quad\Longrightarrow\quad
\mathcal F\left[
\frac1{(|v|^2+t^2)^{1/2}}
\right]
=\frac{2\pi}{|\xi|}e^{-t|\xi|}
\end{align*}
in $\mathcal S'(\R^2)$, proving \eqref{eq:poisson-1}.
Finally,
\begin{align*}
\frac{v}{(|v|^2+t^2)^{3/2}}
=-\nabla_v\frac1{(|v|^2+t^2)^{1/2}}
\end{align*} which gives  \eqref{eq:poisson-3}.
\end{proof}

\section{Proofs of microlocalization lemmas}

The proofs rely on the $L^2$ boundedness theorem of \cite{Zworski2012} which we reproduce here for the sake of completeness:
\begin{theorem}[{\cite[Thm.~4.23]{Zworski2012}}]\label{thm:zworski-L2}
If the symbol $a$ belongs to $S$, then there exist constants $M$ and $C$ such that
\begin{align*}
    \|a^{\mathrm w}(x,hD)\|_{L^2\to L^2}\le C\sum_{|\alpha|\le Mn} h^{|\alpha|/2} \sup_{\R^{2n}} |\partial^\alpha a|.
\end{align*}
In particular, $M$ is a universal constant.
\end{theorem}

\subsection{Proof of Lemma \ref{lem:S-diag}}\label{app:proof-S-diag}

\begin{proof}
We work on the fixed sphere $\Gamma_i$, where $\Sop_{\Gamma_i}$ and $K^*_{\Gamma_i}$ are
classical pseudo-differential operators of order $-1$ \cite[Section~2.3]{ando2025carleman},
\cite{MiyanishiRozenblum2019}, and transport the results by the dilation $y=h\tilde y$. We
write $b(y,D_y)$ for the standard quantization of a symbol $b(y,\eta)$ with $h=1$.

\emph{Symbol.} In the chart $y\mapsto x_i(y)$,
$J_i^{1/2}\Sop_{\Gamma_i}J_i^{-1/2}=p_i(y,D_y)+R_i$, where $R_i$ is smoothing and
$p_i\in S^{-1}_{1,0}$ has principal part
\[
\sigma_{-1}(y,\eta)=-\frac1{2|\eta|_{g_i(y)}},\qquad
|\eta|^2_{g_i(y)}=g_i(y)^{-1}\eta\cdot\eta,
\]
with $|\partial_y^\alpha\partial_\eta^\beta(p_i-\sigma_{-1})(y,\eta)|\le
C_{\alpha\beta}|\eta|^{-2-|\beta|}$ for $|\eta|\ge1$. By Definition~\ref{def:Vh}, $V_{i,h}$
is the unitary dilation $y=h\tilde y$; the dual variables are related by $\eta=\xi/h^2$, and
$h^{-2}p_i(y,D_y)$ becomes $\Op_h(s_{i,h})$ with
\[
s_{i,h}(\tilde y,\xi):=h^{-2}p_i(h\tilde y,\xi/h^2).
\]
We set $s^{\rm diag}_{i,h}:=s_{i,h}$ on $\Omega$. Since $\sigma_{-1}$ is homogeneous of
degree $-1$ and $g_i(h\tilde y)=I+O_{C^\infty}(h^2)$,
\[
h^{-2}\sigma_{-1}(h\tilde y,\xi/h^2)=\sigma_{-1}(h\tilde y,\xi)
=-\frac1{2|\xi|}+O_{C^\infty(\Omega)}(h^2).
\]
Since $|\xi/h^2|\ge ch^{-2}$ on $\Omega$, the chain rule gives
\[
\bigl|\partial_{\tilde y}^\alpha\partial_\xi^\beta
\bigl[h^{-2}(p_i-\sigma_{-1})(h\tilde y,\xi/h^2)\bigr]\bigr|
\le C_{\alpha\beta}h^{-2+|\alpha|-2|\beta|}\,h^{4+2|\beta|}=C_{\alpha\beta}h^{2+|\alpha|}.
\]
This proves \eqref{eq:diag-S-symbol}.

\emph{Localization.} The symbol $s_{i,h}$ is of size $h^{-2}$ near $\xi=0$, which is why
the cutoff $\vartheta_1$ is needed; its effect cannot be controlled by the semiclassical
calculus, and we control it on the fixed sphere. There, $\Op_h(\vartheta)$ and
$\Op_h(\vartheta_1)$ become $a(y,D_y)$ and $a_1(y,D_y)$, with
\[
a(y,\eta)=\vartheta(y/h,h^2\eta),\qquad a_1(y,\eta)=\vartheta_1(y/h,h^2\eta).
\]
These symbols vanish for $|\eta|\le ch^{-2}$, and $h^{-1}\le C|\eta|^{1/2}$,
$h^2\le C|\eta|^{-1}$ on their supports. Hence, uniformly in $h$,
\[
|\partial_y^\alpha\partial_\eta^\beta a(y,\eta)|\le C_{\alpha\beta}(1+|\eta|)^{|\alpha|/2-|\beta|},
\]
that is, $a$ and $a_1$ are bounded in $S^0_{1,1/2}$, and the left-hand side of
\eqref{eq:diag-S-remainder} becomes
$h^{-2}\bigl(((1-a_1)p_i)(y,D_y)+R_i\bigr)a(y,D_y)$. Since $\delta=\frac12<\rho=1$, the
composition calculus of \cite[\S18.1]{HormanderIII1985} gives
$((1-a_1)p_i)(y,D_y)\,a(y,D_y)=c(y,D_y)$, where every term of the asymptotic expansion of
$c$ vanishes, because $1-a_1=0$ near $\supp a$. Hence $c\in S^{-N}_{1,1/2}$ for every $N$,
uniformly in $h$. Moreover $c(y,\eta)$ only involves $a(\cdot,\eta)$, so $c$ vanishes for
$|\eta|\le ch^{-2}$. Integrating by parts in $\eta$, the kernel of $c(y,D_y)$ is bounded by
$C_Nh^N\langle y-y'\rangle^{-4}$, and the Schur test gives $O_{L^2\to L^2}(h^\infty)$. The
term $R_i\,a(y,D_y)$ is $O(h^\infty)$ as well, since $R_i$ is smoothing and $a$ vanishes for
$|\eta|\le ch^{-2}$. The cutoffs $\chi_{\rm cap}$ equal $1$ near $\{|y|\le Ch\}$, which
contains the $y$-projection of $\supp a$, and contribute only $O(h^\infty)$ terms by the same
argument. This proves \eqref{eq:diag-S-remainder}.

\emph{Neumann--Poincar\'e block.} We write $J_i^{1/2}K^*_{\Gamma_i}J_i^{-1/2}=k_i(y,D_y)+R'_i$
with $k_i\in S^{-1}_{1,0}$ and $R'_i$ smoothing. The chain rule, without the factor $h^{-2}$,
gives $k_i(h\tilde y,\xi/h^2)=O_{C^\infty(\Omega)}(h^2)$, and the localization argument
gives
\[
K^*_{ii,h}\Op_h(\vartheta)
=\Op_h\bigl(\vartheta_1k_i(h\tilde y,\xi/h^2)\bigr)\Op_h(\vartheta)+O_{L^2\to L^2}(h^\infty).
\]
Theorem~\ref{thm:zworski-L2} bounds the first operator on the right by $Ch^2$, which gives
\eqref{eq:diag-K-bound}.
\end{proof}

\subsection{Proof of Lemma \ref{lem:diag-S-action}}\label{app:proofsdiagaction}

\begin{proof}

Since $V_{i,h}$ is an $L^2$ isometry on the cap
and the cutoffs are uniformly bounded,
\begin{align*}
\|\Sop_{ii,h}\|_{L^2\to L^2}
&\le C\|\Sop_{\Gamma_i}\|_{L^2\to L^2}
\le C,
\end{align*}
where the last bound is uniform in $h$, since
the spheres have fixed radii.

By \eqref{eq:wkb-wavefront},  $\Op_h(\theta)\psi_h
-\psi_h=O_{L^2}(h^\infty)$ so that for every $N>0$,
\begin{align*}
\|h^{-2}\Sop_{ii,h}
  (I-\Op_h(\theta))\psi_h\|_{L^2}
&\le Ch^{-2}
  \|(I-\Op_h(\theta))\psi_h\|_{L^2}\\
&\le C_N h^{N-2}.
\end{align*}
and therefore we have
\begin{align*}
h^{-2}\Sop_{ii,h}\psi_h=h^{-2}\Sop_{ii,h}\Op_h(\theta)\psi_h+O_{L^2}(h^\infty).
\end{align*}
Now we can replace the operator $\Sop_{ii,h}$ by its symbol.  We take $\Omega\Subset\R^2\times(\R^2\setminus\{0\})$
open with $\supp\vartheta_1\subset\Omega$. Lemma~\ref{lem:S-diag} with $\vartheta=\theta$ gives
$$h^{-2}\Sop_{ii,h}\Op_h(\theta)\psi_h=\Op_h(\vartheta_1s^{\rm diag}_{i,h})\Op_h(\theta)\psi_h
+O_{L^2}(h^\infty).$$
To show that
\begin{align*}
\Op_h(\vartheta_1s^{\rm diag}_{i,h})\Op_h(\theta)\psi_h=\Op_h(\vartheta_1s^{\rm diag}_{i,h})\psi_h
+O_{L^2}(h^\infty),
\end{align*}
we note that in
$\Op_h(\vartheta_1s^{\rm diag}_{i,h})(\Op_h(\theta)-I)\psi_h$, the symbol
$\vartheta_1s^{\rm diag}_{i,h}$ is compactly supported away from $\xi=0$ and bounded with all
derivatives uniformly in $h$.  Using \eqref{eq:diag-S-symbol}: it belongs to $S$ with
seminorms independent of $h$ therefore $a_h\in S$
with seminorms independent of $h$. In the notation of \cite{Zworski2012} $\Op_h=\Op_1$, so
\cite[Remark after Thm.~5.2]{Zworski2012} gives $\Op_h(a_h)=b_h^{\rm w}(\tilde y,hD)$ with
$b_h=a_h+O_S(h)$, and \cite[Thm.~4.23(ii)]{Zworski2012} gives
$\|\Op_h(a_h)\|_{L^2\to L^2}\le C$.
\end{proof}

\subsection{Proof of Lemma \ref{lem:diag-K-action}}\label{app:proofkdiagaction}

\begin{proof}
The scalar operator $K^*_{ii,h}$ acts on the $i$-th component of $\psi_h$. This component is
a scalar WKB state, to which Lemma~\ref{lem:wkb-wavefront} applies with $K=K_A$ and $\theta$
as in \eqref{eq:theta}. We still denote it by $\psi_h$, and write
\begin{align*}
K^*_{ii,h}\psi_h
=K^*_{ii,h}\Op_h(\theta)\psi_h+K^*_{ii,h}\bigl(I-\Op_h(\theta)\bigr)\psi_h .
\end{align*}

\emph{First term.} By \eqref{eq:theta}, $\supp\theta$ is a compact subset of
$\R^2\times(\R^2\setminus\{0\})$. We take $\Omega\Subset\R^2\times(\R^2\setminus\{0\})$ open
with $\supp\theta\subset\Omega$. The bound \eqref{eq:diag-K-bound} of Lemma~\ref{lem:S-diag},
with $\vartheta=\theta$, gives
\begin{align*}
\|K^*_{ii,h}\Op_h(\theta)\|_{L^2\to L^2}\le C_\theta h^2 .
\end{align*}
Since $S$ is real and $(A_h)$ is bounded in $C_c^\infty$ with supports in $K_A$, we have
$\|\psi_h\|_{L^2}=\|A_h\|_{L^2}\le C$. Hence
\begin{align*}
\|K^*_{ii,h}\Op_h(\theta)\psi_h\|_{L^2}\le Ch^2 .
\end{align*}

\emph{Second term.} As in the proof of Lemma~\ref{lem:diag-S-action}, $V_{i,h}$ is an $L^2$ isometry on the cap and the cutoffs are uniformly bounded, so
\begin{align*}
\|K^*_{ii,h}\|_{L^2\to L^2}
\le C\|K^*_{\Gamma_i}\|_{L^2\to L^2}
\le C .
\end{align*}
The last bound is uniform in $h$: $K^*_{\Gamma_i}$ is a pseudo-differential operator of
order $-1$ (see the proof of Lemma~\ref{lem:S-diag}), hence bounded on $L^2(\Gamma_i)$, and
the spheres have fixed radii. By \eqref{eq:wkb-wavefront}, for every $N>0$,
\begin{align*}
\bigl\|K^*_{ii,h}\bigl(I-\Op_h(\theta)\bigr)\psi_h\bigr\|_{L^2}
\le C\bigl\|\bigl(I-\Op_h(\theta)\bigr)\psi_h\bigr\|_{L^2}
\le C_Nh^N .
\end{align*}

The two bounds give $\|K^*_{ii,h}\psi_h\|_{L^2(\R^2)}\le Ch^2$, which implies
\eqref{eq:diag-K-action}.
\end{proof}

\section{Proof of Proposition \ref{prop:wkb-action}}\label{app:proofwkb}

The proof is divided into $5$ steps and relies on a stationary phase theorem which can be found in
H\"ormander's book \cite{hormander2015analysis1}.  We reproduce it here for completeness, as it is the technical core behind the paper.

\begin{theorem}[{\cite[Thm.~7.7.5]{hormander2015analysis1}}]\label{thm:hormander775}
Let $K\subset\R^n$ be a compact set, $X$ an open neighbourhood of $K$ and $k$ a positive integer.
Let $u\in C_0^{2k}(K)$ and $f\in C^{3k+1}(X)$. Assume that $\operatorname{Im}f\ge0$ in $X$ and that there is a point $x_0\in K$ satisfying:
$\operatorname{Im}f(x_0)=0$, $f'(x_0)=0$, $\det f''(x_0)\neq0$ and $f'\neq0$ in $K\setminus\{x_0\}$. Then, for every $\omega>0$, the oscillatory integral admits the following stationary-phase expansion with a controlled remainder:
\begin{multline}\label{eq:hormander-7712}
\Bigl|\int u(x)\,e^{i\omega f(x)}\dd x
-e^{i\omega f(x_0)}\bigl(\det(\omega f''(x_0)/2\pi i)\bigr)^{-\frac12}\sum_{j<k}\omega^{-j}L_ju\Bigr|\\
\le C\omega^{-k}\sum_{|\alpha|\le2k}\sup|D^\alpha u|,\qquad\omega>0.
\end{multline}
Here $C$ is bounded when $f$ stays in a bounded set in $C^{3k+1}(X)$ and $|x-x_0|/|f'(x)|$ has a
uniform bound. With
\[
g_{x_0}(x)=f(x)-f(x_0)-\langle f''(x_0)(x-x_0),x-x_0\rangle/2
\]
which vanishes to third order at $x_0$ we have
\[
L_ju=\sum_{\nu-\mu=j}\ \sum_{2\nu\ge3\mu}i^{-j}2^{-\nu}
\bigl\langle f''(x_0)^{-1}D,D\bigr\rangle^{\nu}\bigl(g_{x_0}^{\mu}u\bigr)(x_0)/\mu!\,\nu!.
\]
This is a differential operator of order $2j$ acting on $u$ at $x_0$. The coefficients are
rational homogeneous functions of degree $-j$ in $f''(x_0),\dots,f^{(2j+2)}(x_0)$ with denominator
$(\det f''(x_0))^{3j}$. In every term the total number of derivatives of $u$ and of $f''$ is at
most $2j$.
\end{theorem}

\begin{proof}[Proof of proposition \ref{prop:wkb-action}]
\emph{Step 1: oscillatory integral.} By \eqref{eq:amp-quantization} and $\psi_h=A_he^{iS/h}$,
\begin{gather*}
\Op_h^{\rm amp}(t_h)\psi_h(\tilde y)
=\frac1{(2\pi h)^2}\int_{\R^4}e^{i\Phi(\tilde y;w)/h}\,u_h(\tilde y;w)\,\dd w,\\
\Phi(\tilde y;w):=(\tilde y-\tilde y')\cdot\xi+S(\tilde y'),\qquad
u_h(\tilde y;w):=t_h(\tilde y,\tilde y',\xi)A_h(\tilde y').
\end{gather*}
By assumption, all derivatives of $u_h$ are bounded on $\overline{\mathcal U}\times\R^4$
uniformly in $h$, and there is $R>0$ such that
$\supp u_h(\tilde y;\cdot)\subset K_A\times\overline{B(0,R)}$ for all
$\tilde y\in\overline{\mathcal U}$ and all $h$.
We take $R\ge\sup_{\overline{\mathcal U}}|\nabla S|$ and fix an open set $\mathcal W$ with
$\overline{\mathcal U}\subset\mathcal W\Subset\mathcal V$. Then
$K:=\overline{\mathcal U}\times\overline{B(0,R)}$ is compact,
$X:=\mathcal W\times B(0,R+1)$ is an open neighbourhood of $K$, and the phases
$\Phi(\tilde y;\cdot)$, $\tilde y\in\overline{\mathcal U}$, are real and form a bounded subset
of $C^m(X)$ for every $m$.

\emph{Step 2: critical point.} We have
\begin{align*}
\nabla_w\Phi(\tilde y;w)=\bigl(\nabla S(\tilde y')-\xi,\ \tilde y-\tilde y'\bigr),
\end{align*}
which vanishes only at $w_0(\tilde y):=(\tilde y,\nabla S(\tilde y))\in K$. There,
$\Phi(\tilde y;w_0(\tilde y))=S(\tilde y)$ and
\begin{align*}
Q:=\partial_w^2\Phi\bigl(\tilde y;w_0(\tilde y)\bigr)
=\begin{pmatrix}\nabla^2S(\tilde y)&-I\\-I&0\end{pmatrix},
\qquad\det Q=1,\qquad\operatorname{sgn}Q=0 .
\end{align*}
Indeed, the quadratic form of $Q$ is
$\langle\nabla^2S\,a,a\rangle-2a\cdot b=-2a\cdot\bigl(b-\tfrac12\nabla^2S\,a\bigr)$: the
change of variables $(a,b)\mapsto(a,b-\tfrac12\nabla^2S\,a)$, of determinant $1$, reduces it
to $-2a\cdot b$.

\emph{Step 3: uniform non-degeneracy.} Since $\nabla S$ is $C^1$ near the compact set
$\overline{\mathcal W}$, it is Lipschitz on $\overline{\mathcal W}$, with a constant $C_S$.
For $\tilde y\in\overline{\mathcal U}$ and $w\in X$,
\begin{align*}
|w-w_0(\tilde y)|
&\le|\tilde y'-\tilde y|+|\xi-\nabla S(\tilde y')|+|\nabla S(\tilde y')-\nabla S(\tilde y)|\\
&\le(1+C_S)|\tilde y'-\tilde y|+|\xi-\nabla S(\tilde y')|
\le(2+C_S)\,|\nabla_w\Phi(\tilde y;w)| .
\end{align*}

\emph{Step 4: stationary phase.} By Steps~1--3, \cite[Thm.~7.7.5]{hormander2015analysis1}
applies in $\R^4$ with $\omega=1/h$ and $k=4$, and its constant is independent of
$\tilde y\in\overline{\mathcal U}$ and $h$. Its prefactor is
\begin{align*}
\det\bigl(Q/(2\pi ih)\bigr)^{-1/2}
=(2\pi h)^2\,|\det Q|^{-1/2}\,e^{i\pi\operatorname{sgn}Q/4}=(2\pi h)^2 ,
\end{align*}
so that
\begin{align*}
\Bigl|\int_{\R^4}e^{i\Phi/h}u_h\,\dd w
-(2\pi h)^2e^{iS(\tilde y)/h}\sum_{j=0}^{3}h^jL_ju_h(\tilde y)\Bigr|
\le Ch^4\sum_{|\alpha|\le8}\sup_w\bigl|\partial_w^\alpha u_h(\tilde y;w)\bigr|
\le Ch^4 .
\end{align*}
Here $L_0u_h(\tilde y)=u_h(\tilde y;w_0(\tilde y))$. For $j\ge1$, $L_ju_h(\tilde y)$ is a
linear combination of the derivatives of $u_h(\tilde y;\cdot)$ of order at most $2j$ at
$w_0(\tilde y)$; its coefficients are smooth functions of $\tilde y\in\mathcal V$, determined
by the derivatives of $S$ at $\tilde y$. Hence the terms $j=2,3$ are $O(h^2)$ uniformly in
$\tilde y$. Dividing by $(2\pi h)^2$, we get, uniformly for
$\tilde y\in\overline{\mathcal U}$,
\begin{align*}
\Op_h^{\rm amp}(t_h)\psi_h(\tilde y)
=e^{iS(\tilde y)/h}\bigl[t_h(\tilde y,\tilde y,\nabla S(\tilde y))A_h(\tilde y)
+hC_h(\tilde y)\bigr]+O(h^2),
\qquad C_h:=L_1u_h .
\end{align*}

\emph{Step 5: coefficients.} For $\tilde y\notin K_A$, $u_h(\tilde y;\cdot)$ vanishes near
$w_0(\tilde y)$, so $\supp C_h\subset K_A$. By the uniform bounds on $u_h$, $(C_h)$ is bounded
in $C_c^\infty(\mathcal U;\C^2)$. Finally, $t_h=t_0+O_{C^\infty}(h)$ near the points
$(\tilde y,\tilde y,\nabla S(\tilde y))$, $\tilde y\in K_A$, which gives
\begin{align*}
t_h(\tilde y,\tilde y,\nabla S(\tilde y))A_h(\tilde y)
=t_0(\tilde y,\tilde y,\nabla S(\tilde y))A_h(\tilde y)+hC_h'(\tilde y),
\end{align*}
with $(C_h')$ bounded in $C_c^\infty(\mathcal U;\C^2)$ and $\supp C_h'\subset K_A$. This is
\eqref{eq:wkb-action} with $B_h=C_h+C_h'$.
\end{proof}

\section{Proof of Lemma \ref{lem:spatial-tail}}\label{app:spatial-tail}

\begin{proof}
We prove the estimate for each block $K^*_{ij,h}$, which acts on the $j$-th component of $\psi_h$, still
denoted by $\psi_h=A_he^{iS/h}$.
We first bound the kernel. The function
$K^*_\delta(x,x')=\langle x-x',\nu_i(x)\rangle/(4\pi|x-x'|^3)$ is homogeneous of degree $-2$
in $x-x'$, so $|\partial_{x'}^\beta K^*_\delta(x,x')|\le C_\beta|x-x'|^{-2-|\beta|}$.
Let $$d:=\dist(K_A,\R^2\setminus\mathcal U)>0.$$ For $\tilde y\notin\mathcal U$,
$|\tilde y|\le r_0/h$ and $\tilde y'\in K_A$, the points $x=x_i(h\tilde y)$ and
$x'=x_j(h\tilde y')$ satisfy $$|x-x'|\ge h|\tilde y-\tilde y'|\ge hd.$$By \eqref{eq:kernel-transport} applied to $T=\chi_{\rm cap}K^*_\delta\chi_{\rm cap}$
\eqref{eq:Kh-Sh},
\begin{align*}
K^*_{ij,h}(\tilde y,\tilde y')
=h^2\chi_h(\tilde y,\tilde y')\bigl(J_i(\tilde y)J_j(\tilde y')\bigr)^{1/2}
K^*_\delta\bigl(x_i(h\tilde y),x_j(h\tilde y')\bigr),
\end{align*}
where $x_j(h\tilde y')$, $J_j(\tilde y')$ and $\chi_{\rm cap}(h\tilde y')$ are smooth
functions of $h\tilde y'$, bounded with all derivatives independently of $h$. Each derivative
in $\tilde y'$ therefore brings a factor $h$, and the chain rule gives, for $h\le1$,
\begin{align*}
\bigl|\partial_{\tilde y'}^\beta K^*_{ij,h}(\tilde y,\tilde y')\bigr|
\le C_\beta\,h^2\sum_{m\le|\beta|}h^m(hd)^{-2-m}\le C_\beta .
\end{align*}
We now integrate by parts. Since $\inf_{\overline{\mathcal U}}|\nabla S|>0$, the operator
\begin{align*}
\mathcal D_h^S:=\frac hi\,\frac{\nabla S(\tilde y')}{|\nabla S(\tilde y')|^2}
\cdot\nabla_{\tilde y'}
\end{align*}
has smooth coefficients on $\mathcal U$ and satisfies $\mathcal D_h^Se^{iS/h}=e^{iS/h}$.
Since $A_h$ is supported in $K_A\Subset\mathcal U$, $N$ integrations by parts give
\begin{align*}
K^*_{ij,h}\psi_h(\tilde y)
=\int_{\R^2}e^{iS(\tilde y')/h}\,\bigl((\mathcal D_h^S)^t\bigr)^N
\bigl[K^*_{ij,h}(\tilde y,\cdot)A_h\bigr](\tilde y')\,\dd\tilde y',
\end{align*}
where $(\mathcal D_h^S)^tb=-\frac hi\nabla\cdot\bigl(b\,\nabla S/|\nabla S|^2\bigr)$. By the
kernel bounds and the bounds on $(A_h)$ in $C_c^\infty$, for every $N$,
\begin{align*}
\sup_{\tilde y\notin\mathcal U,\ |\tilde y|\le r_0/h}\bigl|K^*_{ij,h}\psi_h(\tilde y)\bigr|
\le C_Nh^N .
\end{align*}
Finally, $K^*_{ij,h}\psi_h$ vanishes for $|\tilde y|\ge r_0/h$, because of the cutoff
$\chi_{\rm cap}(h\tilde y)$. Hence
\begin{align*}
\|K^*_{ij,h}\psi_h\|_{L^2(\R^2\setminus\mathcal U)}
\le C_Nh^N\,|B(0,r_0/h)|^{1/2}\le C_Nh^{N-1},
\end{align*}
which is \eqref{eq:spatial-tail}, since $N$ is arbitrary.
\end{proof}

\section{Explicit solution of the eikonal equation}\label{app:eikonal}

\begin{lemma}[A solution of the eikonal equation]\label{lem:eikonal:explicit}
Let $\varrho:=\sqrt{2R_{\rm eff}}$ and define:
\begin{align*}
    s_0(\tilde y):=\frac\varrho2\arcsin\frac{2\varrho\,\tilde y_1}{\varrho^2+|\tilde y|^2}
\end{align*}
The function $s_0$ is smooth on $\R^2\setminus\{(\pm\varrho,0)\}$. At every point of this set, it satisfies $|\nabla s_0|=1/(2\Ht)$ and $\nabla s_0(0)=(1,0)$. Consequently, for $0<\lambda<1/2$, the phase
\begin{align*}
    S(\tilde y)=\log\frac1{2\lambda}\,s_0(\tilde{y})
\end{align*}
solves the eikonal equation \eqref{eq:eikonal} on $\R^2\setminus\{(\pm\varrho,0)\}$.
\end{lemma}
\begin{proof}
Up to the factor $\varrho/2$, $s_0$ is the signed distance to a great circle of
$\mathbb S^2$, read in stereographic coordinates. Let $u=\tilde y/\varrho$, so that
$2\Ht=1+|u|^2$, and let
\begin{align*}
X(u):=\frac{(2u,\,|u|^2-1)}{1+|u|^2}\in\mathbb S^2
\end{align*}
be the inverse stereographic projection. It is conformal
\cite[Lemma~3.4]{lee1997riemannian}:
\begin{align*}
X^*g_{\mathbb S^2}=\frac{4\,|\dd u|^2}{(1+|u|^2)^2},
\qquad\text{hence}\qquad
|\nabla_u(f\circ X)|=\frac{2}{1+|u|^2}\,|\nabla_{\mathbb S^2}f|\circ X
\end{align*}
for every smooth $f$ on an open subset of $\mathbb S^2$. Since
$X_1(u)=2u_1/(1+|u|^2)$, we have $s_0(\tilde y)=f(X(\tilde y/\varrho))$ with
$f:=\frac\varrho2\arcsin X_1$. The tangential gradient of $X_1$ on $\mathbb S^2$ is
$e_1-X_1X$, of norm $(1-X_1^2)^{1/2}$. Hence $f$ is smooth and
$|\nabla_{\mathbb S^2}f|=\varrho/2$ on $\{|X_1|<1\}=\mathbb S^2\setminus\{\pm e_1\}$, and
$X(u)=\pm e_1$ if and only if $\tilde y=(\pm\varrho,0)$. Since
$\nabla_{\tilde y}=\varrho^{-1}\nabla_u$, we get, for $\tilde y\ne(\pm\varrho,0)$,
\begin{align*}
|\nabla s_0(\tilde y)|=\frac1\varrho\cdot\frac{2}{1+|u|^2}\cdot\frac\varrho2
=\frac1{2\Ht(\tilde y)} .
\end{align*}
Finally, $s_0(\tilde y)=\tilde y_1+O(|\tilde y|^3)$ as $\tilde y\to0$, so
$\nabla s_0(0)=(1,0)$.
\end{proof}

\section{Numerical methods} \label{sec:num-methods}

\subsection{Spectral discretization and higher-order checks} \label{sec:num-discretization}

On each sphere, we expand the density in the axisymmetric spherical harmonics
\begin{equation*}
    q_i=\sum_{n=1}^N c_{i,n}Y_n^0,\qquad \text{ where } \qquad Y_n^0(\theta)=\sqrt{\frac{2n+1}{4\pi}}P_n(\cos\theta),
\end{equation*}
where $P_n$ is the Legendre polynomial and the polar axis is the same for both spheres. Omitting $n=0$ imposes zero charge on each sphere.

The change of coefficients $b_{i,n}=-R_i^{3/2}c_{i,n}/\sqrt n$ represents the restriction of $K_\delta^*$ by the real symmetric matrix
\begin{equation*}
    A_N =
    \begin{pmatrix}
        D&G\\G^T&D
    \end{pmatrix},
    \qquad D_{nn}=\frac{1}{2(2n+1)},
\end{equation*}
with
\begin{equation} \label{eq:num-matrix}
    G_{nq}=(-1)^{q+1}\sqrt{\frac{nq}{(2n+1)(2q+1)}}\cdot\frac{(n+q)!}{n!q!}\cdot\frac{R_2^{n+1/2}R_1^{q+1/2}}{(R_1+R_2+\delta)^{n+q+1}}.
\end{equation}
The diagonal entries are the isolated-sphere eigenvalues. The off-diagonal entries follow from the exterior single-layer formula $\mathcal S_{\Gamma_1}[Y_q^0](x)=-R_1^{q+2}Y_q^0(\theta_1)/((2q+1)r_1^{q+1})$ and the translation identity
\begin{align*}
    \frac{P_q(\cos\theta_1)}{r_1^{q+1}}=(-1)^q\sum_{n=0}^{\infty}\binom{n+q}{q}\frac{r_2^n}{d^{n+q+1}}P_n(\cos\theta_2),\qquad r_2<d,
\end{align*}
where $d=R_1+R_2+\delta$ denotes the distance between the centres of the two spheres (see \cite{linden2016interaction}). Here $(r_i,\theta_i)$ are spherical coordinates centred on the sphere $i$. The identity follows by differentiating the Legendre expansion of $1/|x-c_1|$ with respect to $d$. Taking the outward normal derivative on the lower sphere and applying the coefficient change gives $G$. Reversing the spheres gives $G^T$.

Retaining degrees $1,\ldots,N$ on both spheres gives a matrix $A_N$ of size $2N$. Entries of magnitude at most $10^{-15}$ are discarded symmetrically. If $\widehat A_N$ is the resulting sparse matrix, the maximum absolute row sum of the discarded entries bounds $\|A_N-\widehat A_N\|_2$. For each computed unit vector $v$ and eigenvalue $\mu$, we evaluate $\|\widehat A_Nv-\mu v\|_2$ and compare the eigenvalues with those obtained at a smaller truncation.

\begin{table}[htbp]
    \centering
    \begin{tabular}{@{}rrrrrr@{}}
        \toprule
        $\delta$&$N$&comparison $N$&Count in $[-0.5,-0.05]$&Count in $[0.05,0.5]$&$B_N$\\
        \midrule
        $0.05$&$400$&$200$&$3$&$10$&$6.23\times10^{-4}$\\
        $0.01$&$800$&$400$&$9$&$16$&$4.55\times10^{-4}$\\
        $0.005$&$1600$&$800$&$13$&$20$&$2.98\times10^{-4}$\\
        $0.001$&$6400$&$3200$&$31$&$38$&$7.64\times10^{-4}$\\
        \bottomrule
    \end{tabular}
    \caption{Harmonic truncations, computed eigenvalue counts in the displayed intervals, and evaluated bounds for the omitted harmonic degrees.}
    \label{tab:num-spectrum-checks}
\end{table}

Large harmonic degrees are needed to resolve short tangential scales. In particular, the physical phase gradient of $S(y/h)/h$ is $\nabla S(y/h)/\delta$, so the WKB construction can oscillate on lengths of order $\delta$. A spherical harmonic of degree $n$ varies on tangential lengths of order $R_i/n$. This explains why resolving the cap width alone need not resolve its oscillations. Let us note the truncations used for the spectrum are nevertheless assessed by the checks below, not by this scaling argument alone.

To control the omitted degrees, set $\alpha=R_2/d$, $\beta=R_1/d$, and
\begin{align*}
    F_n(a,b)=\frac{\sqrt{ab}}{2(1-b)}\left(\frac a{1-b}\right)^n \qquad \text{and} \qquad T_n(a,b;N)=\frac{\sqrt{ab}}2\sum_{q>N}\binom{n+q}{q}a^nb^q.
\end{align*}
These expressions bound a complete coupling row and its omitted tail, respectively. Since $\alpha+\beta<1$, $F_n$ decreases with $n$. An upper bound for every absolute row sum of $A-P_NAP_N$, where $P_N$ retains degrees at most $N$, is
\begin{align*}
    B_N=\max\Bigl\{&\max_{1\le n\le N}\{T_n(\alpha,\beta;N),T_n(\beta,\alpha;N)\},\\
    &\max\{F_{N+1}(\alpha,\beta),F_{N+1}(\beta,\alpha)\}+\frac1{2(2N+3)}\Bigr\}.
\end{align*}
Symmetry therefore gives $\|A-P_NAP_N\|_2\le B_N$. Self-adjoint spectral perturbation theory yields $d_H(\sigma(A),\sigma(A_N)\cup\{0\})\le B_N$, where the extra zero comes from extending the finite matrix by zero on the omitted coordinates.

The largest paired eigenvalue change under truncation refinement is below $2.3\times10^{-11}$ and the largest recorded finite-matrix residual is below $9.2\times10^{-13}$. The discarded-entry bound is below $3.5\times10^{-14}$. At $\delta=10^{-3}$, the retained coupling coefficients were independently recomputed with 60 and 90 decimal digits and compared with their original double-precision values. The maximum absolute row sum of coefficient differences was approximately $5.0\times10^{-13}$. For eight representative vectors, the quotients $v^*Av/(v^*v)$ changed from the original eigenvalues by at most $5.2\times10^{-14}$, and the evaluated residual estimates including omitted output degrees were at most $1.35\times10^{-13}$.

\subsection{Potential and field evaluation}\label{sec:num-field-evaluation}

For the construction in Section~\ref{sec:num-contact}, the exact cap parametrizations and area factors are
\begin{align*}
    &X_{1,h}(Y)=\left(hY_1,hY_2,\frac\delta2+R_1-\sqrt{R_1^2-h^2|Y|^2}\right),\\
    &X_{2,h}(Y)=\left(hY_1,hY_2,-\frac\delta2-R_2+\sqrt{R_2^2-h^2|Y|^2}\right) \quad \text{and}\\
    &J_{i,h}(Y)=\frac{R_i}{\sqrt{R_i^2-h^2|Y|^2}}.
\end{align*}

We evaluate the single-layer potential and its explicit Cartesian
gradient using tensor-product Gauss-Legendre quadrature, with
additional subdivisions near the observation point. Thus the
field is not obtained by finite differences of sampled potentials.
The contributions of the constant densities subtracted on each
sphere are evaluated analytically.

For the normalization energy, we evaluate the potential at exterior points $x+\varepsilon\delta\nu_x$ and extrapolate the resulting boundary integrals to $\varepsilon=0$. We compare quadratic fits using $\varepsilon=(0.08,0.04,0.02)$ and $(0.04,0.02,0.01)$, retaining the latter estimate, and separately refine the integration. Figure~\ref{fig:num-density} displays the resulting surface density without normalization by its maximum.

\subsection{Sampled maxima and error checks}\label{sec:num-maxima}

For the component-wise growth rates, the maxima are searched on
$y=0$, with $|x|\le0.72\sqrt\delta$ and
$z_-(x)\le z\le z_+(x)$, where $z_-$ and $z_+$ are the facing
surfaces. At the boundaries, we use the exterior, gap-side traces.
The interior-particle traces do not enter these maxima.
Reflection symmetry permits sampling only $x\ge0$. We compare
grids of $33\times9$ and $65\times17$ points and perform three
local $7\times5$ refinements around each component maximum.
These refinements give the same sampled maxima, located on
the contact axis at the facing boundaries.

The boundary traces are estimated by quadratic extrapolation
from vertical distances $(0.008,0.004,0.002,0.001)\delta$.
We compare fits using the first and last three distances and
retain the latter estimate. Halving these distances at the
selected maxima changes the corresponding component values
by less than $7.4\times10^{-9}$ relatively. Additional direct
evaluations near the boundaries give no larger values.
Figure~\ref{fig:num-phase} uses separate interior and exterior
trace estimates, without interpolation across an interface.

At selected boundary points, increasing the integration order
from 12 to 18 changes the extrapolated field components by
at most $1.35\times10^{-10}$ times the larger sampled component
maximum. Independent surface integration of $K_\delta^*q_h$
also checks the normal-trace formulas, with discrepancies below
$2.3\times10^{-9}$ after division by the largest density magnitude
on the tested points of each sphere. Separately, the largest
recorded relative change in the normalization energy under
integration refinement or boundary extrapolation is
$1.36\times10^{-4}$. We also check
$E_h(-x,0,z)=\operatorname{diag}(-1,1,1)
\overline{E_h(x,0,z)}$ and verify that $E_y$ is negligible on
$y=0$.

The rates in Figure~\ref{fig:num-rates} are obtained by fitting
$\log M_j$ against $\log\delta$ at
$\delta=10^{-3},6\times10^{-4},3\times10^{-4},2\times10^{-4},
10^{-4},3\times10^{-5}$. The fitted exponents are $1.00006$
for $E_x$ and $0.99977$ for $E_z$. Restricting to the smallest
three gaps gives $1.00002$ and $0.99992$, respectively.

\bibliographystyle{abbrv}
\bibliography{biblio}

\end{document}